\documentclass{elsarticle}
\usepackage[left=3.5cm, right=3.5cm, top=3cm, bottom=3cm]{geometry}
\usepackage{color}
\usepackage{comment}
 \newcommand{\TR}{\textcolor{red}}
  \newcommand{\TB}{\textcolor{blue!70}}
  \usepackage[normalem]{ulem}
\usepackage{chngcntr}
\usepackage{float}
\usepackage{witharrows}
\usepackage{braket}
\usepackage{tasks}
\usepackage[colorlinks=true]{hyperref} 
\usepackage{soul}
\newcommand{\N}{\mathbb{N}}
\newcommand{\R}{\mathbb{R}}
\usepackage{blkarray}
\usepackage{witharrows,comment}
\usepackage{amsfonts}
\usepackage{epsfig}
\usepackage{latexsym}
\usepackage{amsthm}
\usepackage{amsmath}
\usepackage{amssymb,amsfonts}
\usepackage{array}
\usepackage{enumerate, enumitem}
\usepackage{graphicx}
\usepackage{mathrsfs}
\usepackage{bm}
\usepackage{mathtools}
\usepackage{multirow}
\usepackage{multicol}
\usepackage{nicematrix}
\usetikzlibrary{decorations.pathreplacing}

\newtheorem{theorem}{Theorem}[section]

\newtheorem{lemma}[theorem]{Lemma}
\newtheorem{definition}[theorem]{Definition}
\newtheorem{remark}[theorem]{Remark}

\newtheorem{proposition}[theorem]{Proposition}

\counterwithin{figure}{section}

\usepackage{tikz, pgfplots}

\newcommand{\0}{\textbf{0}}
\renewcommand{\arraystretch}{1.3}
\allowdisplaybreaks
\begin{document}
\title{The full P-vertex problem for base bicyclic graphs}
\author[1]{Aditi Howlader}
 \ead{aditi@iitpkd.ac.in}

\author[2]{Iswar Mahato}
 \ead{iswarmahato02@gmail.com}

\author[3]{Pavankumar Raickwade}
 \ead{prraickwade@gmail.com}
            
\author[4]{K.C. Sivakumar} 
 \ead{kcskumar@iitm.ac.in}
 \address[1]{Department of Mathematics, Indian Institute of Technology Palakkad, Kerala, India}
 \address[2]{Department of Mathematics, SRM University-AP, Andhra Pradesh, India}
 \address[3]{Department of Industrial Engineering and Operation Research, Indian Institute of Technology Bombay, India}             
\address[4]{Department of Mathematics, Indian Institute of Technology Madras, Chennai, Tamil Nadu, India}

\begin{abstract} 
Let $G$ be an underlying simple graph of a real symmetric matrix $A$. Let $A(i)$ be the principal submatrix of $A$ obtained by deleting the $i^\text{th}$ row and the $i^\text{th}$ column of $A$. If $A$ is non-singular and the nullity of $A(i)$ is unity, then the vertex $v_i$ is called a P-vertex of $A$. The full P-vertex problem is to determine if there is a non-singular matrix $A$ such that each vertex of the corresponding graph $G$, is a P-vertex of $A$. In this article, we study the full P-vertex problem for the base bicyclic graphs.\\

\end{abstract}

\maketitle

\section{Introduction}

Let $S^n$ denote the set of all $n\times n$ real symmetric matrices. For $A=[a_{ij}]\in S^n$, consider the sets
\[
    V(A):=\{v_1,\ldots, v_n\}\quad \text{and}\quad E(A):=\{(v_i,v_j)\mid a_{ij}\neq 0,~ i\neq j\}.
\]
With every $A\in S^n$, we associate a simple, undirected graph $G(A)$ with the vertex set $V(A)$ and the edge set $E(A)$. On the other hand, for a simple undirected graph $G$ of size $n$, we associate a set $S(G)\subseteq S^n$ defined as 
\[
    S(G):=\Set{A\in S^n\ |\ G(A)=G}.
\]
The {\it full P-vertex problem} is to identify the graphs $G$ for which there exists $A\in S(G)$ such that 
\begin{enumerate}[label=\upshape(\roman*)]
    \item \label{intro(i)} $\det(A)\neq 0$,
    \item \label{intro(ii)} $\det (A(i))=0$ for all $i\in \{1,\ldots, n\}$, where $A(i)$ denotes the submatrix of $A$ obtained by deleting the $i^{\text{th}}$ row and column.
\end{enumerate}
The terminology of P-vertex was introduced and investigated in \cite{Jhon,Kim0}. For $A\in S^n$, a vertex $v_i\in V(A)$ is called a {\it P-vertex} of $A$ if $\text{nullity}(A(i))=\text{nullity}(A)+1$. The number of P-vertices of $A$ is denoted by $P_\nu(A)$. Notice that the condition~\ref{intro(ii)} above is equivalent to saying every vertex in $V(A)$ is a P-vertex of $A$, and hence the problem is called the `full P-vertex problem'. In \cite{HOWLADER202574}, the following useful framework was proposed to facilitate the investigation of graphs that admit an affirmative answer to the full P-vertex problem.

\begin{definition}
    A simple undirected graph $G$ on $n$ vertices is said to have property (P) if there exists $A\in S(G)$ such that $\det A\neq 0$ and $\det (A(i))=0$ for all $i\in \{1,\ldots, n\}$. In that case, we say that $A$ yields property (P) for the graph $G$.
\end{definition}
In this context, we note the following.
\begin{enumerate}
    \item 
        In \cite{Kim}, the full P-vertex problem was studied for paths and stars. In this work, the authors conjectured several open problems involving the extremal cardinality of P-vertices of some selected graphs, and subsequently almost all of them were resolved  \cite{And,And1,Du1,Eri}.
    \item 
        In \cite{And1}, the authors characterized trees having property (P).
    \item 
       The authors of \cite{And} showed that each cycle has property (P).
    \item 
        Unicyclic graphs were investigated in \cite{HOWLADER202574}, where characterizations were obtained for graphs to have property (P).
\end{enumerate}
A connected graph $G$ is called {\it bicyclic} if the number of edges in $G$ is exactly one more than the number of vertices in $G$. Thus, a bicyclic graph can be obtained from a tree by adding two new edges. Consider the following bicyclic graphs, which we refer to as {\it base graphs}.

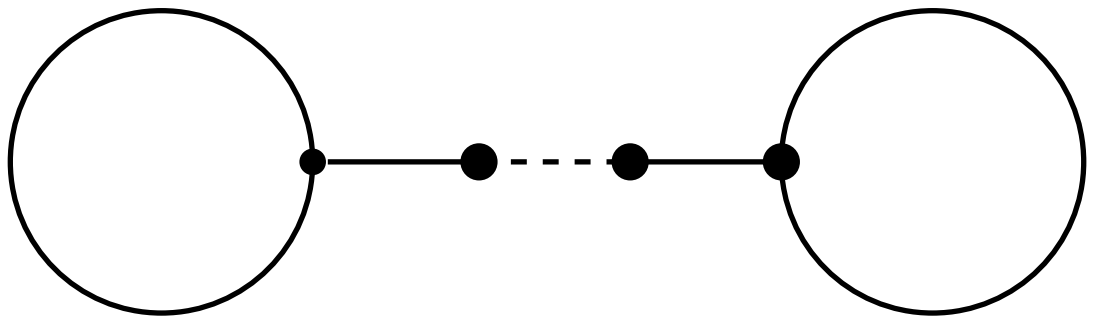
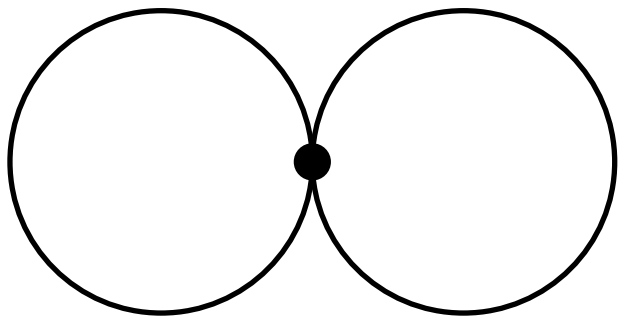
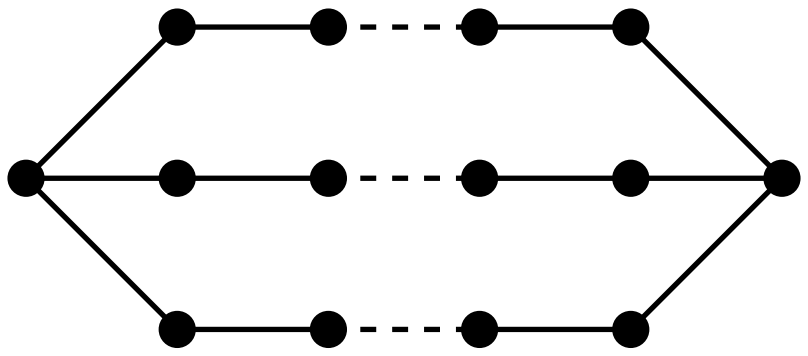
\begin{figure}[H]
    \centering
\begin{tikzpicture}[line width=1pt, node distance=1cm]


\draw (0,0) circle (1);

\filldraw (1,0) circle (2pt);

\draw (1.1,0) -- (2.1,0);

\filldraw (2.1,0) circle (3pt);
\draw[dashed] (2.1,0) -- (3.1,0);
\filldraw (3.1,0) circle (3pt);
\draw (3.1,0) -- (4.1,0);
\filldraw (4.1,0) circle (3pt);

\draw (5.1,0) circle (1);

\node at (2.35, -1.7) { Type I};


\begin{scope}[xshift=9cm]

\draw (0,0) circle (1);

\draw (2,0) circle (1);

\filldraw (1,0) circle (3pt);
\node at (0.6, -0.35) {};
\node at (1.1, -1.5) {Type II};


\end{scope}

\end{tikzpicture}
\end{figure}

\begin{figure}[H]
    \centering
\begin{tikzpicture}[line width=1pt, node distance=1cm]

\filldraw (0,0) circle (3pt);
\filldraw (1,0) circle (3pt);
\filldraw (2,0) circle (3pt);
\filldraw (3,0) circle (3pt);
\filldraw (4,0) circle (3pt);
\filldraw (5,0) circle (3pt);
\filldraw (1,1) circle (3pt);
\filldraw (2,1) circle (3pt);
\filldraw (3,1) circle (3pt);
\filldraw (4,1) circle (3pt);
\filldraw (1,-1) circle (3pt);
\filldraw (2,-1) circle (3pt);
\filldraw (3,-1) circle (3pt);
\filldraw (4,-1) circle (3pt);

\draw (0,0) -- (1,0);
\draw (1,0) -- (2,0);
\draw[dashed] (2,0) -- (3,0);
\draw (3,0) -- (4,0)-- (5,0);
\draw (0,0) -- (1,1) -- (2,1);
\draw[dashed] (2,1) -- (3,1);
\draw (3,1) -- (4,1) -- (5,0);
\draw (0,0) -- (1,-1) -- (2,-1);
\draw[dashed] (2,-1) -- (3,-1);
\draw (3,-1) -- (4,-1) -- (5,0);

\node at (2.5,-2) {Type III};
\end{tikzpicture}
\end{figure}

Observe that, any bicyclic graph can be obtained by attaching paths to the vertices of any of the above three base bicyclic graphs. In this article, we confine our attention to the base bicyclic graphs and obtain a characterization for property (P). The full characterization of bicyclic graphs having property (P) will be considered in a future investigation.

This article unfolds as follows. In Section~\ref{prelim} we provide all the necessary preliminaries required for the contents of this chapter. In Section~\ref{dumbell}, Section~\ref{infinity} and Section~\ref{theta}, we characterize the graphs of Type I, II and III, respectively, having property (P).
\section{Preliminaries}\label{prelim}

In this section, we collect some preliminary results which will be used in the subsequent sections. Throughout this paper, unless otherwise mentioned, we consider only simple undirected graphs. Our notation and definitions resemble closely to that of \cite{HOWLADER202574}.

\begin{definition}
    Let $G$ be a graph with vertex set $V(G)$ and edge set $E(G)$. 
    \begin{enumerate}[label=\upshape(\roman*)]
        \item 
             By $G\setminus \{v\}$ and $G\setminus \{(u,v)\},$ we denote the graphs obtained from $G$ by deleting the vertex $v\in V(G)$ and the edge $(u,v)\in E(G)$, respectively.
        \item 
            For a vertex $v\in V(G)$, $d(v)$ denotes the degree of the vertex $v$.
        \item 
            A path $v_0v_1v_2\hdots v_k$ in $G$ is called a pendant path from a vertex $v_0$ if 
            \[
                d(v_1)=\cdots =d(v_{k-1})=2\quad \text{and}\quad d(v_k)=1.
            \]
        \item 
            For any graph $H$, the graph $G\centerdot H$ denotes the graph obtained by adding an edge between $G$ and $H$. For example:
            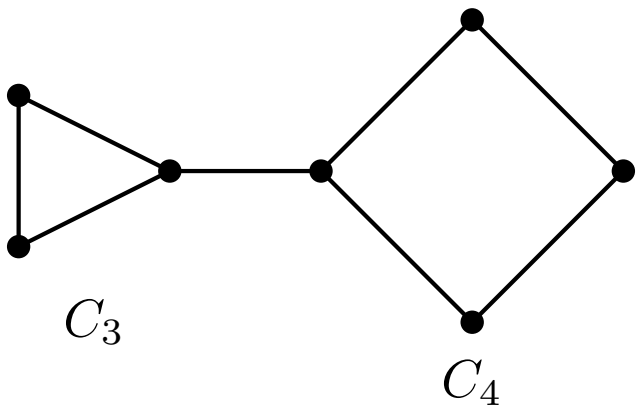
\begin{figure}[H]
                \centering
                \begin{tikzpicture}
                    \filldraw (0,0) circle (2pt); 
                    \filldraw (1,1/2) circle (2pt); 
                    \filldraw (0,1) circle (2pt); 
                    \draw[thick] (0,0)--(1,1/2)--(0,1)--(0,0);
                    \node at (1/2,-1/2) {$C_3$};
                    \draw[thick] (1,1/2)--(2,1/2)--(3,-0.5)--(4,1/2)--(3,1.5)--(2,1/2);
                    \filldraw (2,1/2) circle (2pt); 
                      \filldraw (3,-0.5) circle (2pt); 
                        \filldraw (4,1/2) circle (2pt); 
                          \filldraw (3,1.5) circle (2pt); 
                          \node at (3, -0.9) {$C_4$};
                \end{tikzpicture}
                \caption{$C_3\centerdot C_4$}
                \label{fig:placeholder}
            \end{figure}
            If $H$ is a path, then, in $G\centerdot H$, we only join a pendant vertex of $H$ with $G$.
    \end{enumerate}
\end{definition}

We use the following notation.

\begin{enumerate}
    \item 
        ${\mathbb {R}^{m\times n}}$ denotes the set of all $m \times n$ matrices with real entries.
    \item 
         For $A\in {\mathbb {R}^{n\times n}}$, $A^\top$, $\det (A)$ and $tr(A)$ denote the transpose, determinant and trace  of $A$, respectively.
    \item 
        For $\alpha,\beta\subset \{1,\ldots,n\}$ and $A\in S^n$, let $A(\alpha)$ (respectively $A[\alpha]$) denote the principal submatrix of $A$ obtained by deleting (respectively considering) the rows and columns indexed by $\alpha$. Moreover, the submatrix of $A$ obtained by deleting (respectively considering) the rows in $\alpha$ and the columns in $\beta$ will be denoted by $A(\alpha|\beta)$ (respectively $A[\alpha|\beta]$). 
    \item 
        For $\lambda\in \R$ and $A\in S^n$, $m_\lambda(A)$ denotes the algebraic multiplicity of eigenvalue $\lambda$ of $A$.
    \item 
        Let $v\in \mathbb{R}^n$ be a vector of order $n$. Then $v(i)\in \mathbb{R}^{n-1}$ is obtained by deleting the $i^\text{th}$ entry of $v$.
    \item 
        The matrix $J_{n \times n}$ or simply $J_n$ denotes the $n\times n$ matrix with all entries equal to $1$ and $I_n$ denote the $n\times n$ identity matrix.
    \item 
        Let \textbf{0} denote the matrix with all entries being zero and $e_i$ denote the column vector of appropriate size with $1$ in $i^\text{th}$ position and zeros elsewhere.
    \item 
        Let $E_{ij}$ denote a matrix of appropriate size having exactly one non-zero entry $1$ in $(i,j)^\text{th}$ position and zeros elsewhere.
    \item 
        For any graph $G$ with the vertex set $\{v_1,\ldots, v_n\}$ and edge set $E(G)$, the adjacency matrix of $G$, denoted by $A(G)=[a_{ij}]\in S^n$, is a binary matrix such that $a_{ij}=1$ if and only if $(v_i,v_j)\in E(G)$.
    \item 
        For $n\in \N$, $P_n$ denotes the path of length $n$. For convenience, we reserve the notation $A_n$ for the adjacency matrix of $P_n.$
    \item 
        For $r\in \N$, define $\N_{\geq r}:=\{n \in \N\mid n \geq r\}$.
    \item 
        For $n\in \N_{\geq 3}$, let $C_n$ denote the cycle of length $n$.
\end{enumerate}

Next, we collect some known results about property (P) of certain graphs that will be useful in the subsequent discussions.

\begin{theorem}[{\cite[Theorem 4]{Kim}}] \label{pvpath} For $n\in \N$, the following hold: 
 \begin{enumerate} [label=\upshape(\roman*)]
     \item Let $n$ be even. Then $A(P_n)$ yields property (P) for $P_n$.
     \item Let $n$ be odd. Then $P_n$ does not have property (P). However, there exists a nonsingular matrix $B\in S(P_n)$ such that $P_{\nu}(B)=n-1$.
 \end{enumerate}
\end{theorem}


\begin{proposition}[{\cite[Theorem 2.7]{HOWLADER202574}}]\label{prop::C_n.P1-iff-n-odd}
    The graph $C_n\centerdot P_1$ has property (P) if and only if $n$ is odd.
\end{proposition}


\begin{theorem}[{\cite[Theorem 4.2]{And}}]\label{cycleP}
The cycle $C_n$ has property (P) for every $n\in \N$

    

\end{theorem}

The next remark states that if $A$ yields property (P) for $G(A)$, then all the diagonal entries of $A^{-1}$ are zero.

\begin{remark}\label{rem::inverse-diagonal-entries-zero}
Let $X\in \R^{n\times n}$ be nonsingular, and $\det(X(i))=0$ for some $i$. Then
\[
    e_i^\top X^{-1}e_i=(X^{-1})_{ii}=\frac{\det(X(i))}{\det(X)}=0.
\]
This fact will be used repeatedly. Next, for a graph $G$ on $n$ vertices, if $X\in S(G)$ yields property (P), then $\det(X)\neq 0$ and $\det(X(i)) =0,$ for each $1 \leq i \leq n.$  Hence, all the diagonal entries of $X^{-1}$ are zero. Moreover,
\[
e_i^\top X^{-1} e_j= (X^{-1})_{ij}=(-1)^{i+j}\frac{\det X(j|i)}{\det X}=(-1)^{i+j}\frac{\det X(i|j)}{\det X}=(X^{-1})_{ji}.
\]
\end{remark}

\begin{remark} \label{evenpathdet}
   The matrix $A_n$ (being the adjacency matrix of $P_n,$) with $n$ even, is a tridiagonal matrix with diagonal entries $0$ so that $e_i^{\top} A_n e_i=(A_n)_{ii}=0,$ for all $i$. Also, $\det A_n =(-1)^{\frac{n}{2}}.$ Further, $A_n(1|n)$ is a upper triangular matrix each of whose diagonal entries is $1$. Hence, $$(A_n^{-1})_{1n}=(A_n^{-1})_{n1}=(-1)^{n+1} \frac{\det A_n(1|n)}{\det A_n}=(-1)^{\frac{n+2}{2}}.$$ 
\end{remark}

We will be using the following well known results, repeatedly.
\begin{proposition}\label{prop:schur-sherman-morrison}
    The following results hold.
\begin{enumerate}[label=\upshape(\roman*)]
    \item (Schur complement formula)
        Let $A$ be an $n\times n$ matrix partitioned as
        \[
            A= 
        \left[ {\begin{array}{cc}
        	A_{11} & A_{12} \\
        	A_{21} & A_{22} \\
        	\end{array} } \right],
        \]
        where $A_{11}$ and $A_{22}$ are square matrices. If $A_{11}$ is non-singular, then the Schur complement of $A_{11}$ in $A$ is defined as $A_{22}-A_{21}{A_{11}^{-1}}A_{12}.$ We then have: 
        \[
             \det A= (\det A_{11})(\det(A_{22}-A_{21}{A_{11}^{-1}}A_{12}))
        \]
        Similarly, if $A_{22}$ is nonsingular, then the Schur complement of $A_{22}$ in A is $A_{11}-A_{12}{A_{22}^{-1}}A_{21}$ and 
        \[
            \det A= (\det A_{22})(\det(A_{11}-A_{12}{A_{22}^{-1}}A_{21})).
        \]
    \item (Sherman–Morrison formula) 
        Suppose $ A\in \mathbb {R}^{n\times n}$ is an invertible square matrix and $u,v \in \mathbb{R}^n$. Then $A+uv^\top$ is invertible if and only if $1+v^\top A^{-1} u \neq 0$.
\end{enumerate}

\end{proposition}

The following lemma is used frequently.

\begin{lemma}\label{lemma:detA(i)=det(A)}
    Let $A\in S_n$ be such that $\det A(i)=0$ for some $i\in \{1,\ldots, n\}$. Then, for any $\lambda\in \R$, one has
    \[
        \det (A+\lambda e_ie_i^\top) = \det A
    \]
\end{lemma}
\begin{proof}
    Expanding the determinant along the $i^\text{th}$ row, we get
    \begin{align*}
        \det A &= (-1)^{i+1} a_{i1} \det (A(i|1)) + \cdots + a_{ii} \det (A(i)) +\cdots + (-1)^{i+n} a_{in} 
        \det (A(i|n))\\
        &=(-1)^{i+1} a_{i1} \det (A(i|1)) + \cdots + (\lambda + a_{ii}) \det (A(i)) +\cdots + (-1)^{i+n} a_{in} 
        \det (A(i|n))\\
        &= \det (A+\lambda e_ie_i^\top).
    \end{align*}
\end{proof}

\begin{remark}
    For $X\in S_n$ with the following block decomposition:
    \[
        X=\begin{bmatrix}
          U_{p\times p} & V_{p\times (n-p)}\\
          V^\top_{(n-p)\times p} & W_{(n-p)\times (n-p)}
        \end{bmatrix}_{n\times n}.
    \]
    Notice that $(p+1)^\text{th}$ row of $X$ is the first row of $W$. Hence, for  $p+1\leq i\leq n$, $i^\text{th}$ row of $X$ is the $(i-p)^\text{th}$ row of $W$. Therefore, for $p+1\leq i\leq n$, we write
    \[
        X(i)=\begin{bmatrix}
            U & V(\varnothing|i)\\
            V(i|\varnothing) & W(i-p)
        \end{bmatrix},
    \]
    where $V(\varnothing|i)$ denotes the submatrix obtained by deleting only the $i^\text{th}$ column from $V$.
\end{remark}

\section{Base graphs}

For the three base graphs introduced earlier, we adopt some terminology, as discussed below.

\subsection{Dumbbell graphs}
 
A type I graph will be referred to as a {\it dumbbell} graph. It has three parameters $p,q$ and $r$ with $p,r\in \N_{\geq 3}$ and $q\in \N\cup\{0\}$, and we shall denote it by $\infty(p,q,r)$. We delineate the following three subclasses corresponding to $q=0, q=1, q >1.$ \begin{enumerate}
    \item 
        $\infty(p,0,r): =C_p \centerdot C_r,$ and so it is obtained by adding an edge between the cycles $C_p$ and $C_r$. 
        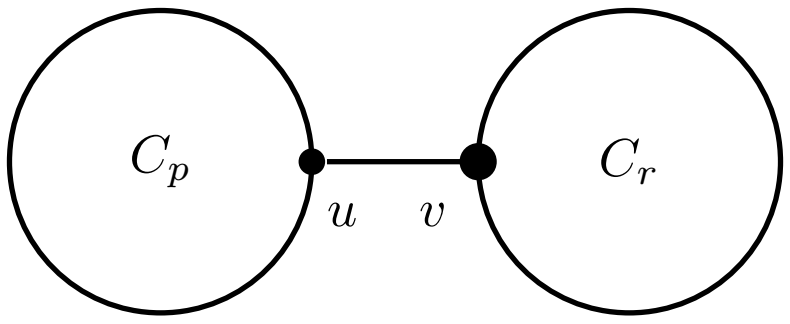
\begin{figure}[H]
            \centering
        \begin{tikzpicture}[line width=1pt, node distance=1cm]
        
        \draw (0,0) circle (1);
        \node at (0,0) {$C_p$};

        \filldraw (1,0) circle (2pt);
        \node at (1.2, -0.35) {$u$};
        
        \draw (1.1,0) -- (2.1,0);
        
        \node at (1.8, -0.35) {$v$};
        
        \filldraw (2.1,0) circle (3pt);
        \draw (3.1,0) circle (1);
        \node at (3.1,0) {$C_r$};
        \end{tikzpicture}
        \caption{$\infty(p,0,r)$}
        \end{figure}
    \item 
        $\infty(p,1,r)$ is the graph obtained by joining a single vertex to the cycles $C_p$ and $C_r$ via an edge.
        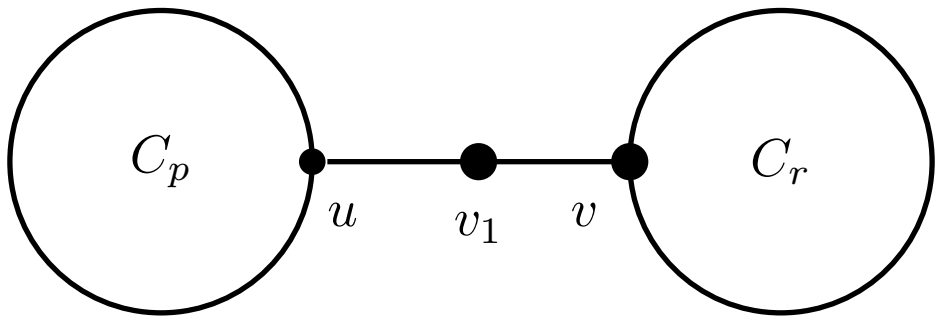
\begin{figure}[H]
            \centering
        \begin{tikzpicture}[line width=1pt, node distance=1cm]
        
        \draw (0,0) circle (1);
        \node at (0,0) {$C_p$};
        
        \filldraw (1,0) circle (2pt);
        \node at (1.2, -0.35) {$u$};
        
        \draw (1.1,0) -- (2.1,0);
        \filldraw (2.1,0) circle (3pt);
        \node at (2.1,-0.2) [anchor=north] {$v_1$};
        \draw (2.1,0)--(3.1,0);
        \filldraw (3.1,0) circle (3pt);
        
        \draw (4.1,0) circle (1);
        \node at (4.1,0) {$C_r$};
        \node at (2.8, -0.35) {$v$};
        \end{tikzpicture}
        \caption{$\infty(p,1,r)$}
        \end{figure}
    \item   
        Let $q\geq 2.$ Consider a path of length $q$: $v_1v_2\ldots v_q$, where $v_1$ and $v_q$ are pendant vertices. We then let $\infty(p,q,r)$ to denote the graph that is obtained by attaching vertex $v_1$ to a vertex of $C_p$ and the vertex $v_q$ to a vertex of $C_r$.
        \begin{figure}[H]
            \centering
        \begin{tikzpicture}[line width=1pt, node distance=1cm]
        \draw (0,0) circle (1);
        \node at (0,0) {$C_p$};
        
        \filldraw (1,0) circle (2pt);
        \node at (1.2, -0.35) {$u$};
        
        \draw (1.1,0) -- (2.1,0);
        \node at (2.1,-0.2) [anchor=north] {$v_1$};
        \node at (3.1,-0.2) [anchor=north] {$v_q$};
        \filldraw (2.1,0) circle (3pt);
        \draw[dashed] (2.1,0) -- (3.1,0);
        \filldraw (3.1,0) circle (3pt);
        \draw (3.1,0) -- (4.1,0);
        \filldraw (4.1,0) circle (3pt);
        
        \draw (5.1,0) circle (1);
        \node at (5.1,0) {$C_r$};
        
        \node at (3.8, -0.35) {$v$};
        \end{tikzpicture}
        \caption{$\infty(p,q,r)$, where $q\geq 2$}
        \end{figure}
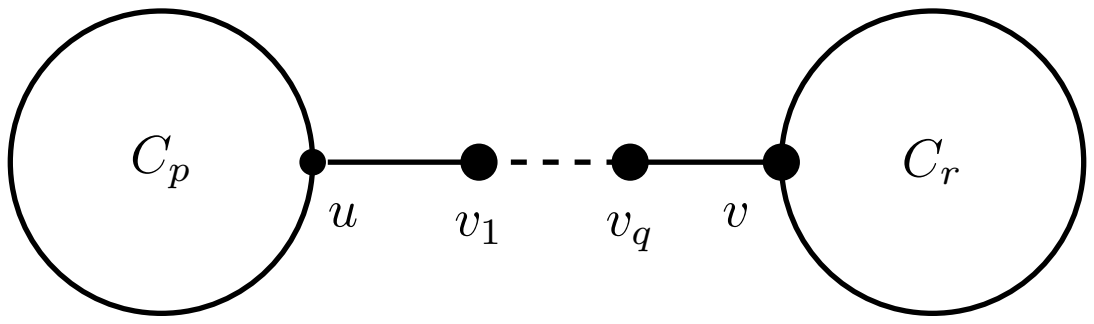
\end{enumerate}

\subsection{Infinity graphs}

A type II graph will be referred to as an {\it infinity graph}. It has two parameters $p$ and $q$ with $p,q\in \N_{\geq 3}$, and we shall denote it by $\infty(p,r)$. The graph $\infty(p,r)$ is obtained by identifying vertices $u\in V(C_p)$ and $v\in V(C_r)$. For example:

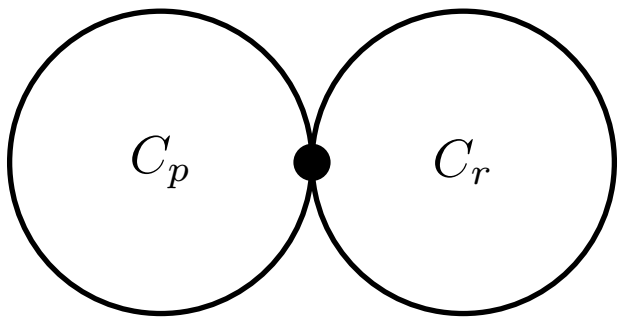
\begin{figure}[H]
    \centering
\begin{tikzpicture}[line width=1pt, node distance=1cm]

\draw (0,0) circle (1);
\node at (0,0) {$C_p$};
\draw (2,0) circle (1);
\node at (2,0) {$C_r$};
\filldraw (1,0) circle (3pt);
\node at (0.6, -0.35) {};
\node at (1.4, -0.35) {};

\end{tikzpicture}
\caption{$\infty(p,r)$}
\end{figure}

\subsection{Theta graphs}
Type III graphs are referred to as {\it theta} graphs and are denoted by $\theta(p,q,r)$. These graphs have three parameters $p,q,r$ with $p,q,r\geq 2$ with at most one being equal to $2$. This graph is obtained by identifying the initial and terminal vertices of three paths, as shown below: 

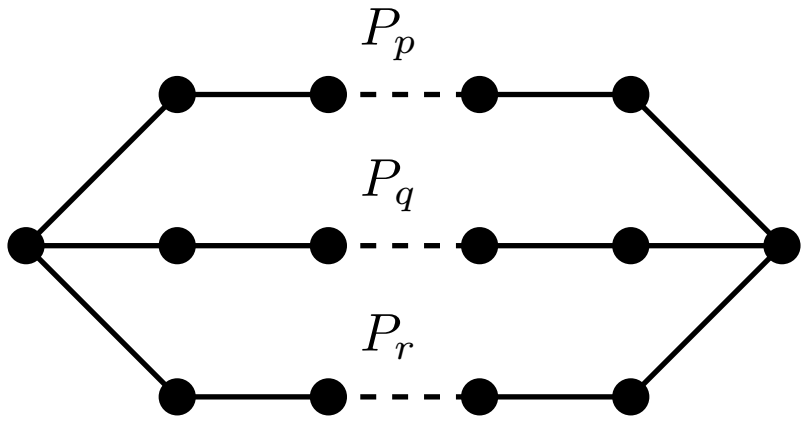
\begin{figure}[H]
    \centering
\begin{tikzpicture}[line width=1pt, node distance=1cm]

\filldraw (0,0) circle (3pt);
\filldraw (1,0) circle (3pt);
\filldraw (2,0) circle (3pt);
\filldraw (3,0) circle (3pt);
\filldraw (4,0) circle (3pt);
\filldraw (5,0) circle (3pt);
\filldraw (1,1) circle (3pt);
\filldraw (2,1) circle (3pt);
\filldraw (3,1) circle (3pt);
\filldraw (4,1) circle (3pt);
\filldraw (1,-1) circle (3pt);
\filldraw (2,-1) circle (3pt);
\filldraw (3,-1) circle (3pt);
\filldraw (4,-1) circle (3pt);

\draw (0,0) -- (1,0);
\draw (1,0) -- (2,0);
\draw[dashed] (2,0) -- (3,0);
\draw (3,0) -- (4,0)-- (5,0);
\draw (0,0) -- (1,1) -- (2,1);
\draw[dashed] (2,1) -- (3,1);
\draw (3,1) -- (4,1) -- (5,0);
\draw (0,0) -- (1,-1) -- (2,-1);
\draw[dashed] (2,-1) -- (3,-1);
\draw (3,-1) -- (4,-1) -- (5,0);

\node at (2.4,1.4) {$P_{p}$};
\node at (2.4,0.4) {$P_{q}$};
\node at (2.4,-0.6) {$P_{r}$};
\end{tikzpicture}
\caption{$\theta(p,q,r)$}
\end{figure}

\section{Property (P) for dumbbell graphs}\label{dumbell}

In this section, we characterize dumbbell graphs having property (P). First, let us consider the following graph operation yielding graphs that are more general than dumbbell graphs.

\begin{definition}
    For graphs $G_1$ and $G_2$, by $G_1\odot_{P_1} G_2$, we mean the graph obtained by attaching a single vertex (called the central vertex) to exactly one vertex of both the graphs. 
\end{definition}
Note that, in particular, if $G_1:=C_p$ and $G_2:=C_r$ for some $p,r\in \N_{\geq 3}$, then $G_1\odot_{P_1} G_2=\infty(p,1,r)$, a dumbbell graph. For example:
\begin{figure}[H]
    \centering
     \begin{tikzpicture}
    \filldraw (2,0) circle (2pt);
    \filldraw (2,1) circle (2pt);
    \filldraw (2,-1) circle (2pt);

    \draw (2,-1)--(2,0)--(2,1);
    \filldraw (4,0) circle (2pt);
    \filldraw (5,1) circle (2pt);
    \filldraw (5,-1) circle (2pt);

    \draw (4,0)--(5,1)--(5,-1)--(4,0);

    \filldraw (3,0) circle (2pt);
    \draw (2,0)--(3,0)--(4,0);

    \draw (5,-1.2) circle (0.1pt) node[anchor=north]{$C_3$};
    \node at (3,-2.5) {$P_3\odot_{P_1} C_3$};


    \begin{scope}[xshift=9cm]
        \filldraw (2,0) circle (2pt);
    \filldraw (2,1) circle (2pt);
    \filldraw (2,-1) circle (2pt);
    \draw (2,-1)--(2,0)--(2,1);
     \filldraw (3,0) circle (2pt);
    \draw (2,0)--(3,0);
      \node at (2,-2.5) {$(P_3\odot_{P_1} C_3)\setminus C_3$};
    \end{scope}
\end{tikzpicture}
\caption{Illustration of $G_1\odot_{P_1} G_2$ with $G_1:=C_4$ and $G_2:=C_3$.}
    \label{fig:placeholder1}
\end{figure}
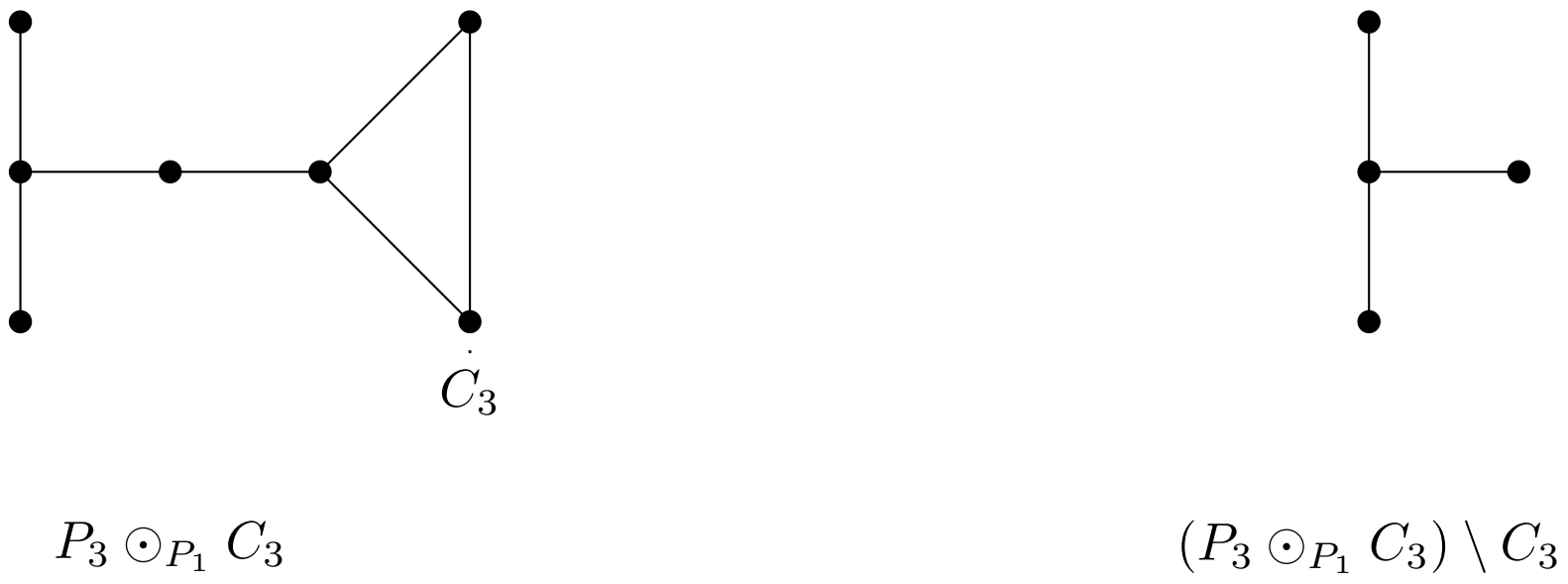


\begin{theorem}\label{G_1-odot-P_1-G_2}
    For simple graphs $G_1$ and $G_2$, the graph $G_1\odot_{P_1} G_2$ has property (P) if and only if either both $G_1$ and $(G_1\odot_{P_1} G_2)\setminus G_1$ have property (P); or both $G_2$ and $(G_1\odot_{P_1} G_2)\setminus G_2$ have property (P).
\end{theorem}
\begin{proof}
{\bf Necessity:} \\
Let $G:=G_1\odot_{P_1} G_2$ and let $B\in S(G)$ yield property (P), for $G$. Let $V(G_1):=\{v_1, \ldots, v_{n-1}\}$ and $V(G_2):=\{v_{n+1}, \ldots, v_{n+m}\}$, and we denote the central vertex by $v_n$, so that $|V(G_1\odot_{P_1} G_2)|=n+m$. With the above labelling, we have:
    \begin{equation}\label{eq::formB-dumbell}
       B= \begin{bmatrix}
            A_1 & \vline\hspace{10pt} \begin{matrix}
                0\\\vdots\\0\\a
            \end{matrix} \hspace{10pt}\vline& {\bf 0}\\
            \hline
            \begin{matrix}
                0\ldots 0 & a
            \end{matrix} & \vline\hspace{9.5pt} \alpha \hspace{9pt}\vline&  \begin{matrix}
                b& 0\ldots 0
            \end{matrix}\\
            \hline
            {\bf 0}& \vline\hspace{10pt} \begin{matrix}
                b\\ 0\\\vdots\\ 0
            \end{matrix}\hspace{10pt}\vline & A_2
        \end{bmatrix}, 
    \end{equation}
where $A_1\in S(G_1), A_2\in S(G_2), a,b\in \R\setminus \{0\}$ and $\alpha\in \R.$ The matrix $B$ is nonsingular and $\det (B(i))=0,$ for all $i,~1 \leq i \leq m+n$. We have $$0=\det (B(n))= \det (A_1) \det (A_2)$$ and so at least one of $A_1, A_2$ is singular. However, since $B$ is nonsingular, we have $$1=m_{0}(B(n)) = m_{0}(A_1) + m_{0}(A_2)$$ and so exactly one of the matrices $A_1, A_2$ is singular. Assume that $\det (A_1)=0$ and $\det (A_2)\neq 0$. We show that $A_2$ yields property (P) for $G_2$. Define $H:=(G_1\odot_{P_1} G_2)\setminus G_2$ and $A\in \R^{n \times n}$ by 
    \[
        A:=\begin{bmatrix}
            A_1 & \vline\hspace{10pt} \begin{matrix}
                0\\\vdots\\0\\a
            \end{matrix}\\
            \hline
            \begin{matrix}
                0\cdots 0 & a
            \end{matrix} & \vline\hspace{8pt} \alpha
        \end{bmatrix}_{n\times n} \in S(H).
    \]
We also show that $A$ yields property (P) for $H$. If $A_1$ is nonsingular and $A_2$ is singular, an entirely similar argument ensues, to show that $G_1$ and $(G_1\odot_{P_1} G_2)\setminus G_1$ have property (P).
    
First, observe that, since $\det A(n)=\det (A_1)=0$, by Lemma~\ref{lemma:detA(i)=det(A)}, for any $\lambda \in \R$, we get 
\begin{align*}
    \det (A+\lambda e_ne_n^\top) =\det A = -a^2 \det A(n,n-1)
\end{align*}
Next, since $A_2$ is nonsingular, by Proposition~\ref{prop:schur-sherman-morrison}, 
    \begin{equation}\label{eq::detB-dumbell}
        \det B = \det A_2 \det (A - b^2(e_1^\top A_2^{-1} e_1) e_n e_n^\top)) = \det A_2 \det A,
    \end{equation}
   so that $\det (A)\neq 0$. Moreover,  
   since $\det(A)= -a^2\det (A_1(n-1))$, we obtain $\det (A_1(n-1))\neq 0$. Next, 
   \begin{equation}\label{eq::detB(n+1)-dumbell}
        \det (B(n+1)) = \det (A) \det (A_2(1))
    \end{equation}
    and so, $\det (A_2(1))=0$. By Remark \ref{rem::inverse-diagonal-entries-zero}, $e_1^\top A_2^{-1} e_1=0$. Again, by Proposition~\ref{prop:schur-sherman-morrison}, for $1\leq i<n-1$, we get
    \begin{equation}\label{eq::det(B(i))-dumbell}
        \det B(i) = \det (A_2)~ \det (A(i) - b^2 (e_1^\top A_2^{-1}e_1) e_n e_n^\top) = \det (A_2) \det (A(i)),
    \end{equation}
    showing that all the vertices $v_i, ~1\leq i< n-1$ are P-vertices of $A$. Already, $$\det (A(n))=\det (A_1) = 0$$ and so $v_n$ is a P-vertex of $A$. Observe that 
    \begin{align}
       0 &= \det B(n-1) \notag\\
       &= \det (A_1(n-1)) \det \begin{bmatrix}
            \alpha \hspace{9pt}\vline&  \begin{matrix}
                b& 0\ldots 0
            \end{matrix}\\
            \hline
            \begin{matrix}
                b\\ 0\\\vdots\\ 0
            \end{matrix}\hspace{10pt}\vline & A_2
        \end{bmatrix} \notag\\
        & =\det (A_1(n-1))(\alpha - b^2 e_1^\top A_2^{-1} e_1) \det (A_2)\notag\\
        & = \alpha \det (A_1(n-1))\det (A_2). \label{eq::det(B(n-1))-dumbell}
    \end{align}
    As noted earlier, $\det (A_2)\neq 0$ and $\det (A_1(n-1))\neq 0$, and so $\alpha=0$, implying that 
    \[
        \det(A(n-1))=\alpha \det(A_1(n-1))=0.    
    \]
    Thus, $v_{n-1}$ is also a P-vertex of $A$, completing the proof that $H$ has property (P).

    To complete the necessity part, we must show that $A_2$ has full P-vertices. First, recall that $A_2$ is nonsingular and that $\det A_2(1) = 0.$ Also, for any $1< i\leq m$, 
    \begin{align}
          0&=\det B(n+i)\notag\\
          &= \det (A) \det (A_2(i) - b^2 (e_n^\top A^{-1} e_n) e_1 e_1^\top)\notag\\
          &= \det (A) \det (A_2(i)), \label{eq::detB(n+i)-dumbell} 
    \end{align}
    so that $\det (A_2(i))=0$ for every $1<i\leq m$. Thus, $G_2$ has property (P).
    
    \vspace{0.3cm}
    
    \textbf{Sufficiency:} By symmetry, it is enough to show that if $G_2$ and $H:=G_1\odot_{P_1}G_2\setminus G_2$ have property (P), then so does $G_1\odot_{P_1} G_2.$  Let 
    \[
        A:=\begin{bmatrix}
            A_1 & \vline\hspace{10pt} \begin{matrix}
                0\\\vdots\\0\\a
            \end{matrix}\\
            \hline
            \begin{matrix}
                0\cdots 0 & a
            \end{matrix} & \vline\hspace{8pt} \alpha
        \end{bmatrix}_{n\times n} \in S(H),\quad \text{with}~A_1\in S(G_1),
    \]
     yield property (P) for $H$, and let $A_2\in S(G_2)$ yield property (P) for $G_2$, i.e., $A$ and $A_2$ are nonsingular matrices with full P-vertices. Observe the following for $A$:
     \begin{align*}
         &0 \neq \det(A)=-a^2\det(A_1(n-1))+\alpha \det(A_1),\\
         &0=\det(A(n))=\det (A_1),\\
         &0=\det(A(n-1))=\alpha \det (A_1(n-1)).
     \end{align*}
     Thus, $$\det(A_1(n-1))\neq 0,~\det(A_1)=0 \quad \textit{and} \quad \alpha=0.$$ Consider the matrix $B\in S(G_1\odot_{P_1}G_2)$ as in \eqref{eq::formB-dumbell} (with $\alpha=0$). Then, $$\det(B(n))=\det(A_1)\det(A_2)=0$$ and by \eqref{eq::detB-dumbell}, we then have $\det(B)\neq 0$. Also, by \eqref{eq::detB(n+1)-dumbell}, \eqref{eq::det(B(i))-dumbell}, \eqref{eq::det(B(n-1))-dumbell} and \eqref{eq::detB(n+i)-dumbell}, it follows that $B$ yields full P-vertices for the graph $G_1\odot_{P_1}G_2.$
\end{proof}



Recall that, for any graph $G$ and a path $P_k$ for $k\in \N$, by $G\centerdot P_k$ we mean the graph obtained by attaching one pendant vertex of $P_k$ to a host vertex of $G$ via an edge. Also, we set $G\centerdot P_0:=G$

\begin{figure}[H]
    \centering
    \begin{tikzpicture}
        \filldraw (0,0) circle (2pt);
    \filldraw (2,0) circle (2pt) node[anchor=south]{$u$};
    \filldraw (1,1) circle (2pt);
    \filldraw (1,-1) circle (2pt);
    \filldraw (4,0) circle (2pt);
     \draw (0,0)--(1,1)--(2,0)--(1,-1)--(0,0);
     \filldraw (3,0) circle (2pt);
    \draw (2,0)--(3,0)--(4,0);
    \end{tikzpicture}
    \caption{$C_4\centerdot P_2$ with $u$ being the host vertex}
    \label{fig:placeholder2}
\end{figure}
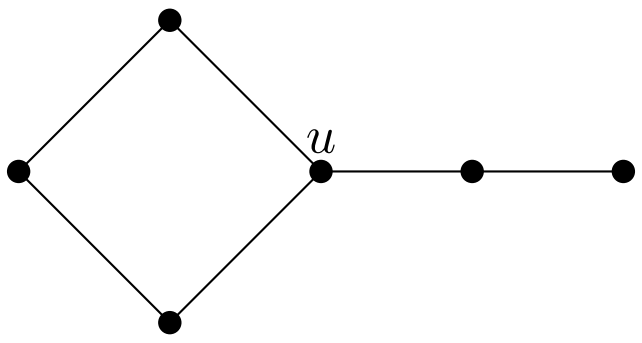


\begin{proposition}[{\cite[Theorem 4.2.]{HOWLADER202574}}]\label{prop::pendant-path}
    Let $n\in \N_{\geq 3}$.
    \begin{enumerate}[label=\upshape(\roman*)]
        \item Let $k$ be odd. Then $C_n\centerdot P_k$ has property (P) if and only if $n$ is odd.
        \item Let $k$ be even. Then $C_n\centerdot P_k$ has property (P).
    \end{enumerate}
\end{proposition}

Since $\infty(p,0,r)=C_p\centerdot C_r$, the next result will be useful in determining whether $\infty(p,0,r)$ possess property (P) or not.

\begin{theorem}\label{G1-P2-G2}
 Let $G_1$ and $G_2$ be two graphs having property (P). Then $G_1\centerdot G_2 $ has property (P).
\end{theorem}
\begin{proof}
 Result follows from \cite[Theorem 5.3]{SHARMA2025}.
\end{proof}

Since $\infty(p,q,r)=C_p\odot_{P_q}C_r$, as an immediate consequence of 
Theorem~\ref{G1-P2-G2} and Proposition~\ref{prop::C_n.P1-iff-n-odd}, we get the following result.

\begin{theorem} \label{Type I main}
For $p,q\in \N_{\geq 3}$ and $q\in \N\cup \{0\}$, the following holds.
\begin{enumerate}[label=\upshape(\roman*)]
    \item 
        Let $q$ be odd. Then $\infty (p,q,r)$ has property (P) if and only if at least one among $p,r$ is odd.
    \item 
        Let $q$ be even. Then $\infty (p,q,r)$ always has property (P) regardless of the choice of $p$ and $r$.
\end{enumerate}
\end{theorem}
\begin{proof}
     The case $q=0$ follows from Theorem~\ref{G1-P2-G2}. By Theorem~\ref{G_1-odot-P_1-G_2}, it follows that $\infty(p,1,r)=C_p\odot_{P_1}C_r$ has property (P) if and only if  either both $C_p$ and $C_r\centerdot P_1$ has; or both $C_r$ and $C_p\centerdot P_1$ has. Hence, by Proposition~\ref{prop::pendant-path} (i), we get that $\infty(p,1,r)$ has property (P) if and only if at least one among $p$ and $r$ is odd. For $q\geq 2$, $\infty(p,q,r)$ can be interpreted as the graph $G_1\odot_{P_1}G_2$ where $G_1:=C_p\centerdot P_1$ and $G_2:= C_r\centerdot P_{q-2}$ with $C_r\centerdot P_0=C_r$.
     \begin{figure}[H]
        \centering
        \begin{tikzpicture}
            \draw (-1,0) circle (1cm);
            \node at (-1,0) {$C_p$};
            \node (A) at (-1,-1) {};
            \filldraw (1,0) circle (2pt);
            \node (B) at (1,0) {};
            \filldraw (2,0) circle (2pt);
            \filldraw (3,0) circle (2pt);
            \filldraw (4,0) circle (2pt);
            \draw (0,0)--(1,0)--(2,0)--(3,0);
            \draw[dashed] (3,0)--(4,0);
            \draw (4,0)--(5,0);
            \draw (6,0) circle (1cm) node {$C_r$};
            \node (D) at (6,-1) {};
            \node (C) at (3,-0.15) {};  

            \draw[decorate, decoration={brace,mirror,amplitude=10pt}]
      (A.south west) -- (B.south east)
      node[midway,below=10pt] {$G_1$};
      \draw[decorate,
      decoration={brace,mirror,amplitude=8pt}]
      (C.south west) -- (D.south east)
      node[midway,below=10pt] {$G_2$};
        \end{tikzpicture}   
        \caption{$\infty(p,q,r)$ interpreted as $G_1\odot_{P_1}G_2$}
        \label{fig:placeholder3}
    \end{figure}
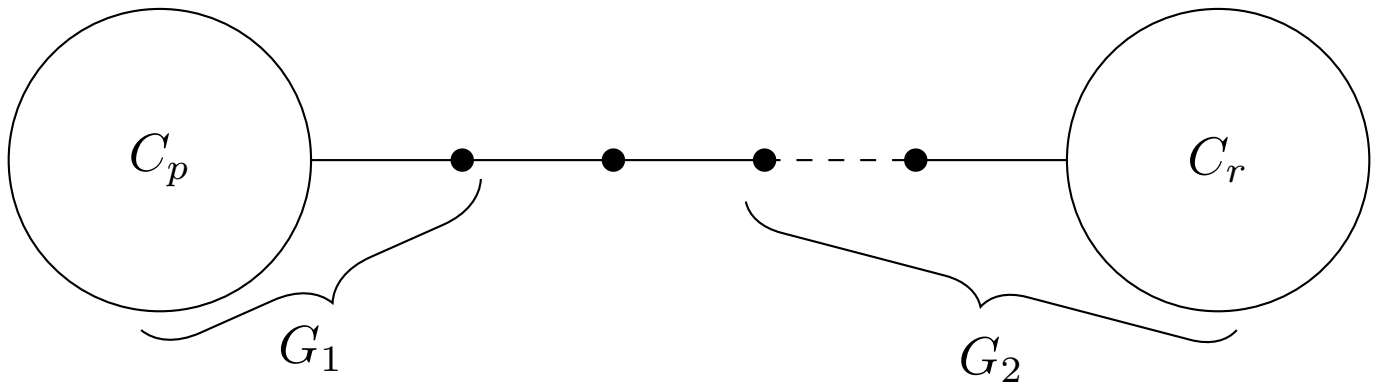
    Thus, by Theorem~\ref{G_1-odot-P_1-G_2}, $\infty(p,q,r)$ has property (P) if and only if either both $C_p\centerdot P_1$ and $C_r\centerdot P_{q-1}$ have property (P); or both $C_p\centerdot P_2$ and $C_r\centerdot P_{q-2}$ have property (P).
    \begin{enumerate}[label=\upshape(\roman*)]
        \item 
            Let $q\geq 2$ be odd. By Proposition~\ref{prop::pendant-path} (ii), $C_r\centerdot P_{q-1}$ and $C_p\centerdot P_2$ have property (P). Hence, by Proposition~\ref{prop::pendant-path} (i), $\infty(p,q,r)$ has property (P) if and only if at least one among $p,r$ is odd.
        \item 
            Let $q\geq 2$ be even. Again by Proposition~\ref{prop::pendant-path} (ii), both $C_p\centerdot P_2$ and $C_r\centerdot P_{q-2}$ have property (P), and so does $\infty(p,q,r)$. \qedhere
    \end{enumerate}
\end{proof}

\section{Property (P) for infinity graphs}\label{infinity}
In this section, we characterize the graphs $\infty(p,r)$ having property (P). 

\begin{theorem} \label{oneoddimpliesP}
Let $p$ and $r$ be positive integers with at least one of them being odd. Then $\infty(p,r)$ has property (P).  
\end{theorem}

\begin{proof}
For the graph $\infty(p,r)$, we adopt the following labelling: 

 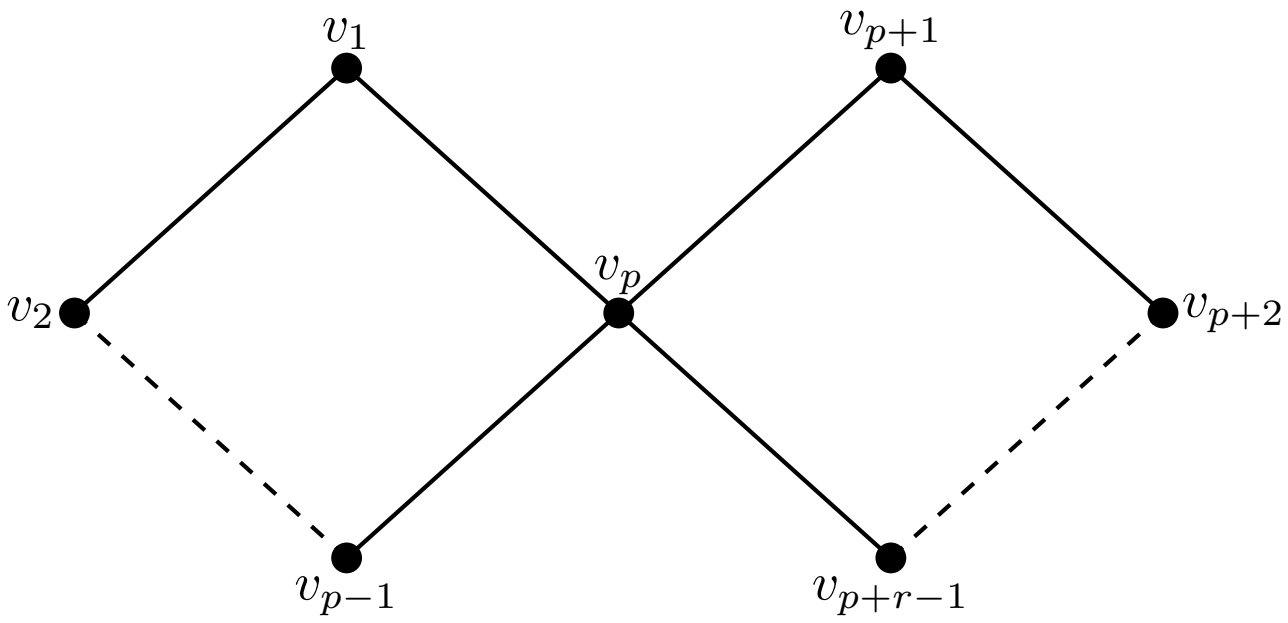
\begin{figure}[H]\label{infinity graph}
    \centering
\begin{tikzpicture}[scale=0.9]

\filldraw (0,0) circle (3pt) node[anchor=east]{$v_2$};
\filldraw (2,1.8) circle (3pt)node[anchor=south]{$v_1$};
\filldraw (4,0) circle (3pt)node[anchor=south]{$v_p$} ;
\filldraw (2,-1.8) circle (3pt)node[anchor=north]{$v_{p-1}$};
\filldraw (6,1.8) circle (3pt)node[anchor=south]{$v_{p+1}$};
\filldraw (6,-1.8) circle (3pt)node[anchor=north]{$v_{p+r-1}$};
\filldraw (8,0) circle (3pt)node[anchor=west]{$v_{p+2}$};

\draw[thick] (0,0) -- (2,1.8) -- (4,0) -- (6,1.8) -- (8,0);
\draw[thick] (2,-1.8)--(4,0);
\draw[thick][dashed] (0,0) -- (2,-1.8);

\draw[thick] (4,0) -- (6,-1.8);
\draw[thick][dashed] (6,-1.8) -- (8,0);


\end{tikzpicture}
\caption{$\infty(p,r)$}
\end{figure}

\noindent Observe that the number of vertices in $\infty(p,r)$ is $p+r-1.$ Without loss of generality, assume that $r$ is odd. Let $A_{r-1} \in S(P_{r-1})$ be the adjacency matrix of the even path $P_{r-1}$, and let $M\in S(C_p)$ be such that $M$ yields property (P) for $C_p$; the existence of such a matrix $M$ is guaranteed by Theorem \ref{cycleP}. Choose 
\[
   b:=\frac{1}{\sqrt{2}}\quad  \text{and}\quad c:=(-1)^{\frac{r-1}{2}}\frac{1}{\sqrt{2}}.
\]
For $x=(b, 0,\ldots, 0, c)\in \mathbb{R}^{r-1}$, define 
\[
   C := \left[ \begin{array}{c|c}
    M- e_p e_p^{T}  &  e_{p}x^\top\\
    \hline
    x e_{p}^\top  & A_{r-1}
   \end{array}\right]\in S(\infty(p,r)).
\]
We claim that $C$ yields property (P) for $\infty(p,r)$. Note that $A_{r-1}$ yields property (P) for $P_{r-1}$. Set $A:=M - e_p e_p^\top$. By  Remark~\ref{rem::inverse-diagonal-entries-zero}, we know that $(A_{r-1}^{-1})_{ii}=0$ for every $i\in \{1,\ldots, r-1\}$, and by Remark~\ref{evenpathdet} we get
\begin{equation}\label{eq:rem-2.6}
    \det (A_{r-1}) = (-1)^{\frac{r-1}{2}} \quad \text{and} \quad
    (A_{r-1}^{-1})_{1(r-1)}=(-1)^{\frac{r+1}{2}}.    
\end{equation}
By \eqref{eq:rem-2.6}, we get
\begin{align}
    x^\top A_{r-1}^{-1}x &= \frac{1}{2}(e_1 + (-1)^{\frac{r-1}{2}}e_{r-1})^\top A_{r-1}^{-1}(e_1 + (-1)^{\frac{r-1}{2}} e_{r-1})\notag\\
& = \frac{1}{2}\left[ (A_{r-1}^{-1})_{11}+(A_{r-1}^{-1})_{(r-1)(r-1)}  + 2 (-1)^{\frac{r-1}{2}}(A_{r-1}^{-1})_{1(r-1)}\right] \notag\\
& = (-1)^{\frac{r-1}{2}} (-1)^{\frac{r+1}{2}}\notag\\
&=-1.\label{choice-of-x}
\end{align}
Then, by Proposition~\ref{prop:schur-sherman-morrison}, we get 
\begin{align}
   \det (C) & =  \det A_{r-1} ~ \det(A-(x^\top A_{r-1}^{-1}x)e_pe_{p}^\top) \notag\\
& = \det A_{r-1} \det (A+e_p e_p^\top) \notag \\
& = \det A_{r-1} \det M\notag\\
& \neq 0 \label{eq:infty(p,r)-(i1)}.    
\end{align}
For $1\leq i \leq p-1$ and $e_{p-1}\in \mathbb{R}^{p-1}$, we have 
\begin{align}
\det (C(i))&= \det \left[ \begin{array}{c|c}
    A(i)  &  e_{p-1}x^\top\\
    \hline
    x e_{p-1}^\top  & A_{r-1}
 \end{array}\right] \notag\\
 & = \det A_{r-1}  \det(A(i)-(x^\top A_{r-1}^{-1}x)e_{p-1}e_{p-1}^\top )\notag\\
 & = \det A_{r-1} \det (A(i)+ e_{p-1}e_{p-1}^\top)\notag\\
 &= \det A_{r-1} \det M(i) \notag \\
 & = 0 \label{eq:infty(p,r)-(ii)}.
\end{align}
Also,  
\begin{equation}\label{eq:infty(p,r)-(iii)}
   \det (C(p))= \det (A(p)) \det (A_{r-1}) = \det (M(p)) \det (A_{r-1})  = 0.
\end{equation}
Since $\det (M(p))=0$ and $\det (M)\neq 0$, by Lemma~\ref{lemma:detA(i)=det(A)}, it follows that $A=M-e_pe_p^\top$ is invertible. Further, 
\[
   e_{p}^\top A^{-1} e_{p}= \frac{\det (A(p))}{\det (A)}=\frac{\det (M(p))}{\det (A)}=0.
\]
Since $A_{r-1}$ yields property (P) for the path $P_{r-1}$, we get
\begin{align}
\det (C(p+1))& = \det \left[ \begin{array}{c|c}
A  &  c e_{p}e_{r-2}^\top\\
    \hline
    c e_{r-2}e_{p}^\top  & A_{r-1}(1)
 \end{array}\right]\notag\\
 & = \det (A) \det(A_{r-1}(1)- c^2 (e_{p}^\top A^{-1} e_{p})e_{r-2}e_{r-2}^\top)\notag\\
 & = \det (A) \det (A_{r-1}(1)) \notag\\
 & = 0 \label{eq:infty(p,r)-(iv)}.
\end{align}

\noindent Next, consider $i$ such that $p+2\leq i \leq p+r-2$, so that $2\leq i-p\leq r-2$. We intend to show that $\det C(i)=0$ using the fact that $\det (A_{r-1}(i-p))=0$. We are using the same vector $x:=(b, 0,\ldots, 0, c)\in \R^{r-2}$ as earlier, however with one zero coordinate less. Then, 
\begin{align}
\det (C(i))&=\det \left[ \begin{array}{c|c}
    A  &  e_{p} x^\top\\
    \hline
    x e_{p}^\top  & A_{r-1}(i-p)
 \end{array}\right],\notag\\
 &= \det (A) \det (A_{r-1}(i-p)- (e_{p}^\top A^{-1} e_{p})xx^\top)\notag \\
 & = \det (A) \det (A_{r-1}(i-p))\notag \\
 & =  0\label{eq:infty(p,r)-(v)}.
 \end{align}
Finally,
\begin{align}
\det (C(p+r-1))& = \det \left[ \begin{array}{c|c}
A  &  b e_{p}e_{r-2}^\top\\
    \hline
   b e_{r-2}e_{p}^\top  & A_{r-1}(r-1)
 \end{array}\right]\notag\\
 & = \det (A) \det(A_{r-1}(r-1)- b^2 (e_{p}^\top A^{-1} e_{p}) e_{r-2}e_{r-2}^\top)\notag\\
 & = \det (A) \det A_{r-1}(r-1)=0. \label{eq:infty(p,r)-(vi)}
\end{align}
Hence, by \eqref{eq:infty(p,r)-(i1)}, \eqref{eq:infty(p,r)-(ii)}, \eqref{eq:infty(p,r)-(iii)}, \eqref{eq:infty(p,r)-(iv)}, \eqref{eq:infty(p,r)-(v)} and \eqref{eq:infty(p,r)-(vi)}, it follows $\infty(p,r)$ has property (P). This completes the proof.
\end{proof}

The next result proves that the converse of Theorem \ref{oneoddimpliesP} also holds. 

\begin{theorem} \label{Type II main}
Let $\infty(p,r)$ possess property (P). Then at least one of $p, r$ is odd.
\end{theorem}
\begin{proof}
First, note that every matrix $C\in S(\infty(p,r))$ is of the form
{\small \[
       C= \begin{bmatrix}
            A & \vline\hspace{10pt} \begin{matrix}
                x\\0 \\\vdots\\0\\y
            \end{matrix} \hspace{10pt}\vline& {\bf 0}\\
            \hline
            \begin{matrix}
               x & 0 \cdots 0 & y
            \end{matrix} & \vline\hspace{10pt} a \hspace{10pt}\vline&  \begin{matrix}
                b& 0\cdots 0 & c
            \end{matrix}\\
            \hline
            {\bf 0}& \vline\hspace{10pt} \begin{matrix}
                b\\ 0\\\vdots\\ 0 \\ c
            \end{matrix}\hspace{10pt}\vline & B
        \end{bmatrix} \in \mathbb{R}^{(p+r-1) \times (p+r-1)},
    \]}
\noindent where $A\in S(P_{p-1}), B\in S(P_{r-1})$, $a\in \R$ and $b,c,x,y \in \R\setminus \{0\}.$ Set 
\[
    E:= C[1,\ldots,p] \in \mathbb{R}^{p \times p}
\]
and 
$F \in \mathbb{R}^{p \times r-1}$ be the matrix corresponding to the zero matrix on the top right of $C$ along with the row $w:=(b,0\ldots,0, c)^\top \in \mathbb{R}^{r-1}$ so that $F=e_pw^\top$, with $e_p\in \mathbb{R}^p$. Suppose that $C$ yields property (P) for $\infty(p,r)$. Notice that 
\[
    m_0(C(p))= m_0(A)+m_0(B).
\]
Thus, $v_p$ is a P-vertex of $C$ if and only if precisely one among $\det (A), \det (B)$ is zero. Consider the case $\det A=0$ (so that $\det B\neq 0$). The proof for the other case is entirely similar. Set $\gamma: = w^\top B^{-1}w$.
Then, we have 
\begin{equation}
\begin{split}
\label{eqa}
    0\neq \det (C) & = \det (B) \det (E - F B^{-1} F^\top)\\
    &=\det (B) \det (E- e_pw^\top B^{-1} w e_p^\top)\\
    & = \det (B)  \det (E-(w^\top B^{-1} w)e_p e_p^\top) \\
    & = \det (B)  \det (E- \gamma e_{p} e_{p}^\top).
    \end{split}
\end{equation}
Thus $D:=E-\gamma e_{p} e_{p}^\top$ is nonsingular.
Hence, by Lemma~\ref{lemma:detA(i)=det(A)}, it follows that $\det (E)=\det(D) \neq 0$, hence $D$ is nonsingular. 
Further, by Remark~\ref{rem::inverse-diagonal-entries-zero},
  $$e_p^\top E^{-1} e_{p}=\frac{\det (E(p))}{\det (E)}=\frac{\det (A)}{\det (E)}=0.$$
In view of this, we obtain the next three identities. 
\begin{equation}
\begin{split}\label{eqb}
   0=\det (C(p+1))&=\det \left[ \begin{array}{c|c}
   E  & ce_pe_{r-2}^\top \\
   \hline
   ce_{r-2}e_p^\top  & B(1)
\end{array}\right], \\
&= \det (E)~ \det (B(1)- c^2 (e_p^\top E^{-1} e_{p}) e_{r-2}e_{r-2}^\top)\\
&= \det (E) \det (B(1)),
\end{split}
\end{equation}
with $e_{r-2}\in \R^{r-2}$. For $i=p+2, \ldots, p+r-2$,
\begin{equation}
\begin{split}
\label{eqc}
   0=\det C(i)= & \det \left[ \begin{array}{c|c}
   E  & e_py^\top \\
   \hline
   ye_p^\top  & B(i-p)
\end{array}\right], \\
&= \det (E) ~\det (B(i-p) - (e_p^\top E^{-1}e_p) yy^\top)\\
    & = \det (E)~ \det B(i-p), 
    \end{split}
\end{equation}
so that $y \in \mathbb{R}^{r-2}$, and finally
\begin{equation}
\begin{split}\label{eqd}
   0=\det C(p+r-1)&=\det \left[ \begin{array}{c|c}
   E  & be_pe_{1}^\top \\
   \hline
   be_{1}e_p^\top  & B(r-1)
\end{array}\right], \\
&= \det (E)~ \det (B(r-1)- b^2 (e_p^\top E^{-1}e_p) e_1 e_{1}^\top)\\
&= \det (E) \det (B(r-1)).
\end{split}
\end{equation}
Using \eqref{eqb}, \eqref{eqc}, \eqref{eqd}, along with the fact that $E$ is invertible, we may now conclude that $\det(B(i))=0$ for all $i\in \{1, \ldots, r-1\}$. Thus, we have shown that $P_{r-1}$ has property (P), and so by Theorem \ref{pvpath},  $r$ is odd. 

\end{proof}

Next, we summarize the conclusion of the two results discussed in this section.

\begin{theorem} \label{inftysummary}
The infinite graph $\infty(p,r)$ possesses  property (P) if and only if at least one among $p$ and $r$ is odd.
\end{theorem}




\section{Property (P) for theta graphs}\label{theta}

In this section, we characterize the $\theta(p,q, r)$ graphs that possess property (P). For $p,r\in \N_{\geq 3}$ and $q\in \N_{\geq 2}$, we consider the following three cases separately:
\begin{enumerate}[label=\upshape(\roman*)]
    \item 
        All the integers $p,q,r$ are odd;
    \item 
        Exactly two among $p, q, r$ are even;
    \item 
        Exactly two among $p,q,r$ are odd;
\end{enumerate}

\subsection{All three are odd}
\begin{theorem}\label{theta;odd}
    For all odd integers $p,q,r \geq 3$, the theta graph does not have property (P).
\end{theorem}
\begin{proof}
    Let us suppose to the contrary that $\theta(p,q,r)$ has property (P), so that there exists $X\in S(\theta(p,q,r))$ with $\det(X)\neq 0$ and $\det (X(i))=0$ for all $i$. Also, if $[y_{ij}]=Y:=X^{-1}$, then, by Remark~\ref{rem::inverse-diagonal-entries-zero}, we get $y_{ii}=0$ for all $i$, and
    \begin{equation}\label{eq::path-sums}
        \sum_{\underset{j\neq i}{j=1}}^{p+q+r-4} x_{ij}y_{ij}=1 \quad \forall i.
    \end{equation}
    In what follows, we make repeated use of this identity, by varying the index $i$. Adopting  the following labelling for $\theta(p,q,r)$, we refer to $v_1, v_2, \ldots, v_p$ as the {\it upper path}, call $v_1, v_{p+q-2}, \ldots, v_{p+1}, v_p$ as the {\it middle path} and the path $v_1, v_{p+q-1}, \ldots,v_{p+q+r-4}, v_p$ as the {\it lower path}:
    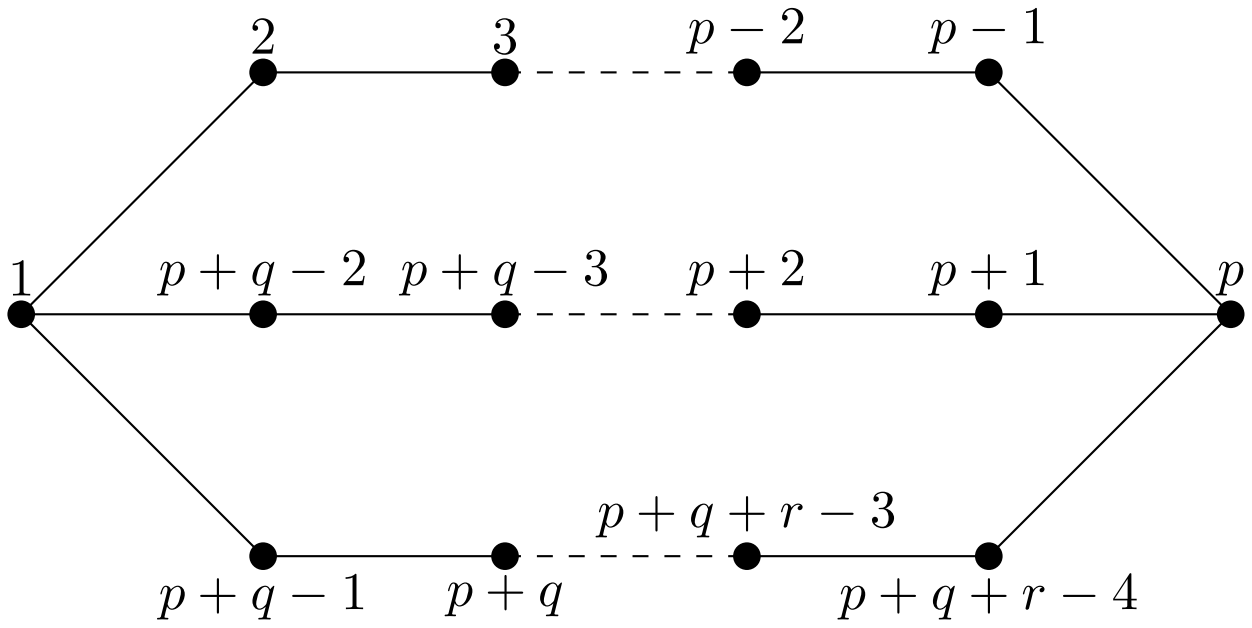
\begin{figure}[H]\label{theta graph}
    \centering
\begin{tikzpicture}[scale=0.8]

\filldraw (0,0) circle (3pt) node[anchor=south]{$1$};
\filldraw (2,0) circle (3pt)node[anchor=south]{$p+q-2$};
\filldraw (4,0) circle (3pt)node[anchor=south]{$p+q-3$} ;
\filldraw (6,0) circle (3pt)node[anchor=south]{$p+2$};
\filldraw (8,0) circle (3pt)node[anchor=south]{$p+1$};
\filldraw (10,0) circle (3pt)node[anchor=south]{$p$};
\filldraw (2,2) circle (3pt)node[anchor=south]{$2$};
\filldraw (4,2) circle (3pt)node[anchor=south]{$3$};
\filldraw (6,2) circle (3pt)node[anchor=south]{$p-2$};
\filldraw (8,2) circle (3pt)node[anchor=south]{$p-1$};
\filldraw (2,-2) circle (3pt)node[anchor=north]{$p+q-1$};
\filldraw (4,-2) circle (3pt) node[anchor=north]{$p+q$};
\filldraw (6,-2) circle (3pt)node[anchor=south]{$p+q+r-3$};
\filldraw (8,-2) circle (3pt)node[anchor=north]{$p+q+r-4$};

\draw (0,0) -- (2,0) -- (4,0);
\draw (6,0)--(8,0)--(10,0);
\draw[dashed] (4,0) -- (6,0);

\draw (0,0) -- (2,2) -- (4,2);
\draw[dashed] (4,2) -- (6,2);
\draw (6,2) -- (8,2) -- (10,0);

\draw (0,0) -- (2,-2) -- (4,-2);
\draw[dashed] (4,-2) -- (6,-2);
\draw (6,-2) -- (8,-2) -- (10,0);

\end{tikzpicture}
\caption{$\theta(p,q,r)$}
\end{figure}

\noindent For the upper path ($2 \leq i \leq p-1$), by \eqref{eq::path-sums}, we have
\begin{align*}
    x_{12}y_{12} + x_{23}y_{23} &= 1 \\
    x_{23}y_{23} + x_{34}y_{34} &= 1 \\
    x_{34}y_{34} + x_{45}y_{45} &=1\\
    &\vdots\\
    x_{(p-3)(p-2}y_{(p-3)(p-2)} + x_{(p-2)(p-1)}y_{(p-2)(p-1)} &=1 \\
    x_{(p-2)(p-1)}y_{(p-2)(p-1)}+ x_{(p-1)p}y_{(p-1)p}&=1 
\end{align*}
Successive subtractions yield 
\[
    x_{12}y_{12}=x_{34}y_{34}=\cdots=x_{(p-2)(p-1)}y_{(p-2)(p-1)}
\]
and
\begin{equation}\label{eq::x23}
    x_{23}y_{23}=x_{45}y_{45}=\cdots=x_{(p-1)p}y_{(p-1)p}.
\end{equation}
Next, for the lower path ($p+q-1 \leq i \leq p+q+r-4$), by a similar calculations as above, we get
\begin{equation}\label{eq::10}
    \begin{split}
        x_{1(p+q-1)}y_{1(p+q-1)}&=x_{(p+q)(p+q+1)}y_{(p+q)(p+q+1)}\\
        &=\ldots\\
        &=x_{(p+q+r-3)(p+q+r-4)}y_{(p+q+r-3)(p+q+r-4)}
    \end{split}
\end{equation}
Setting $i=1$ in \eqref{eq::path-sums}, we obtain
\begin{align}
    x_{12}y_{12} + x_{1(p+q-2)}y_{1(p+q-2)} + x_{1(p+q-1)}y_{1(p+q-1)}&=1 \label{eq;:4}.
\end{align}
Subtracting \eqref{eq::path-sums} for $i=2$, from (\ref{eq;:4}), we get 
\begin{equation}\label{eq::8}
     x_{1(p+q-2)}y_{1(p+q-2)} + x_{1(p+q-1)}y_{1(p+q-1)} - x_{23}y_{23} = 0
\end{equation}
Next, for (the corner vertices) $i=p$ and $i=p+q+r-4$, by \eqref{eq::path-sums}, the relationships:
\begin{align}
    x_{(p-1)p}y_{(p-1)p} + x_{p(p+1)}y_{p(p+1)} + x_{p(p+q+r-4)}y_{p(p+q+r-4)} &= 1\label{eq::6}\\
    x_{(p+q+r-3)(p+q+r-4)}y_{(p+q+r-3)(p+q+r-4)} + x_{p(p+q+r-4)}y_{p(p+q+r-4)} &= 1\label{eq::7},
\end{align}
which on subtraction,  yields: 
\begin{equation}\label{eq::9}
    x_{(p-1)p}y_{(p-1)p} + x_{p(p+1)}y_{p(p+1)} = x_{(p+q+r-3)(p+q+r-4)}y_{(p+q+r-3)(p+q+r-4)}.
\end{equation}
Observe that the last equations of \eqref{eq::x23} and \eqref{eq::10} are $$x_{23}y_{23}=x_{(p-1)p}y_{(p-1)p}$$ and $$x_{1(p+q-1)}y_{1(p+q-1)}=x_{(p+q+r-3)(p+q+r-4)}y_{(p+q+r-3)(p+q+r-4)},$$ respectively. Using these, when \eqref{eq::8} and \eqref{eq::9} are added, we obtain:

\begin{equation}\label{eq::3}
     x_{1(p+q-2)}y_{1(p+q-2)} + x_{p(p+1)}y_{p(p+1)} =0
\end{equation}
Next, consider the sub-path from $v_{p+1}$ to $v_{p+q-2}$ along the middle path (going in the reverse direction). This gives us, for $p+1\leq i\leq p+q-2$, the following identities:
\begin{align}
    x_{1(p+q-2)}y_{1(p+q-2)} &=x_{(p+q-3)(p+q-3)}y_{(p+q-3)(p+q-3)} \notag \\
    & = \cdots \notag\\
    & = x_{(p+2)(p+1))}y_{(p+2)(p+1))},\label{eqn::1}
\end{align}
and by substituting $i=p+1$, eq. \eqref{eq::path-sums} yields 
\begin{equation}\label{eq::2}
    x_{(p+2)(p+1)}y_{(p+2)(p+1)} + x_{p(p+1)}y_{p(p+1)} = 1.    
\end{equation}
\eqref{eq::3}, \eqref{eqn::1} and \eqref{eq::2} imply $1=0$, an absurdity. Hence, we have shown that $\theta(p,q,r)$ does not have property (P).
\end{proof}

\subsection{Exactly two are even}

In this subsection, we will prove that the theta graph $\theta(p,q,r)$ has property (P) if at least two of the parameters are even. To prove the main result, we need the following results:

\begin{lemma}\label{lem:det_one_entry_even_path}
     Consider $A_{2l}$ and $Y\in \mathbb{R}^{k \times k}$. If $c\in \mathbb{R}$ and $X \in \mathbb{R}^{(k+2l) \times (k+2l)}$ is partitioned as 
  \[X=\left[ \begin{array}{c|c}
     Y  &  ce_ie_j^\top\\
     \hline
      ce_je_i^\top  & A_{2l}
  \end{array}\right],\]
  then $\det (X)=\det A_{2l} \cdot \det Y$.
\end{lemma}

\begin{proof}
By Theorem \ref{pvpath}, $A_{2l}$ yields property (P). Therefore, by the Schur complement formula, we have
\begin{align}\label{eqn:det_X}
    \det X &=\det A_{2l} \det (Y-c^2(e_j^\top A_{2l}^{-1}e_j)e_ie_i^\top)
\end{align}
 Since $A_{2l}$ has property (P), $(A_{2l}^{-1})_{jj}=0$ for all $j=1,2,\hdots,2l$. Hence,  $e_j^\top A_{2l}^{-1}e_j=(A_{2l}^{-1})_{jj}=0$. Therefore, from \eqref{eqn:det_X}, we have $\det X=\det A_{2l}\cdot \det Y$.
\end{proof}

\begin{lemma}\label{lem:nullity_B_1}
Let $N \in \mathbb{R}^{n \times n}$ be a matrix with
$\operatorname{nullity}(N) = m \ge 1$. For $U, V \in \mathbb{R}^{n \times k}$, define $B = N + UV^\top$.
If $k < m$, then $\det(B) = 0.$
\end{lemma}

\begin{proof}
Let $\mathcal{N} = \ker(A)$ with $\dim(\mathcal{N}) = m$. For any $x \in \mathcal{N}$,
\[
Bx = Nx + UV^\top x = UV^\top x.
\]
Thus, the restriction of $B$ to $\mathcal{N}$ coincides with $UV^\top$, whose rank is at most $k$. Hence
\[
\operatorname{rank}(B|_{\mathcal{N}}) \le k < m.
\]
Therefore, $B|_{\mathcal{N}}$ is not injective, so there exists a nonzero $x \in \mathcal{N}$ such that
\[
Bx = 0.
\]
Thus $\ker(B) \neq \{0\}$, and hence $B$ is singular. Therefore, $\det(B) = 0.$
\end{proof}

\begin{lemma}\label{theta1:X}
 For $b\in \R \setminus \{0\},$ consider $$X:=\left[\begin{array}{ccc}
        b & 1 & 0 \\
        1 & b & 1 \\
        0 & 1 & b   
\end{array}\right]$$
Then 
\begin{enumerate}[label=\upshape(\roman*)]
    \item $\det X = -b,$ and $\det X(1) = \det X(3) = 0$, $\& ~\det X(2)=b^2=1$, 
    \item $(X^{-1})_{11}=(X^{-1})_{33}=0$, and $(X^{-1})_{13}=-\frac{1}{b}$.
\end{enumerate}   
\end{lemma}
\begin{proof}
 Since $X$ is a $3 \times 3$ matrix, the results in (i) can be easily obtained, and (ii) follows from Remark \ref{rem::inverse-diagonal-entries-zero}.   
\end{proof}

\begin{lemma}\label{lem:oddtridiagonal}
Any tridiagonal matrix of odd order and with diagonal entries zero is singular.
\end{lemma}
\begin{proof}
Consider an $n \times n$ tridiagonal matrix $T_n$ of odd
order, defined by
\[
T_n =
\begin{pmatrix}
0 & b_1 &  &   &  \\
c_1 & 0 & b_2 &  &  \\
 & c_2 & \ddots & \ddots & \\
 &  & \ddots & 0 & b_{n-1} \\
 &  &  & c_{n-1} & 0
\end{pmatrix}.
\]
Let
$f_k = \det(T_k)$,
where $T_k$ is the leading $k \times k$ principal
submatrix of $T_n$. Observe that, $f_1=\det(T_1)=0$.\\
Using the recurrence relation
for the determinant of a tridiagonal matrix, we obtain
\[
f_k = a_k f_{k-1}-c_{k-1}b_{k-1}f_{k-2}.
\]
Thus,
\[
\begin{aligned}
f_n
&= -c_{n-1}b_{n-1}f_{n-2}\\
&= (-1)^2 c_{n-1}c_{n-3}
   b_{n-1}b_{n-3}f_{n-4}\\
&\quad \vdots\\
&= (-1)^{\frac{n-1}{2}}
(c_{n-1}c_{n-3}\cdots c_2)
(b_{n-1}b_{n-3}\cdots b_2) f_1
&=0.\end{aligned}
\]
Hence, $T_n$ is singular. Hence proved.
\end{proof}

\begin{lemma}\label{lem:det_expression}
    For odd $p \in \N_{\geq 3}$ and $b, c\in \R\setminus\{0\}$ with $b^2=1$, let $N_{b,c}\in \mathbb{R}^{p \times p}$ be defined by
  \begin{align}\label{eqn:matrix_M}
   N_{b,c}:=\left[\begin{array}{c|c}
X & e_3e_1^\top+c  e_1e_{p-3}^\top\\
\hline
e_1e_3^\top+ c e_{p-3} e_1^\top& A_{p-3}\\
\end{array}\right],
\end{align}
where $e_1,e_{p-3} \in \mathbb{R}^{p-3}$ and $ X=\left[\begin{array}{ccc}
        b & 1 & 0 \\
        1 & b & 1 \\
        0 & 1 & b   
\end{array}\right]$. Then the following hold:
\begin{enumerate}[label=\upshape(\roman*)]
    \item 
        $\det N_{b,c}=2c+(-1)^{\frac{p-1}{2}} b(c^2+1)$,
   \item $\det N_{b,c}(i)=\begin{cases}(-1)^{\frac{p-1}{2}} (c^2-1),& \text{for $i=2$}\\
        0, & \text{for $1 \leq i \leq p$, $i\neq 2$.}\\
    \end{cases}$
\end{enumerate}
\end{lemma}

\begin{proof}

(i) Since $A_{p-3}$ is the adjacency matrix of even path $P_{p-3}$ satisfying property (P), by Schur Complement formula and Remark \ref{evenpathdet}, we have
{\small \begin{align*}
   \det N_{b,c} &=\det A_{p-3} \det \big[X-(e_3e_1^\top+c  e_1e_{p-3}^\top) A_{p-3}^{-1} (e_1e_3^\top+ c e_{p-3}e_1^\top)\big]\\
   &= \det A_{p-3} \det \big[X-(e_1^\top A_{p-3}^{-1} e_1) e_{3}e_{3}^\top - c(e_1^\top A_{p-3}^{-1} e_{p-3}) e_{3}e_{1}^\top - c (e_{p-3}^\top A_{p-3}^{-1} e_{1}) e_{1}e_{3}^\top\\
&~~~~~~~~~~~~~~~~~~~~~~~~~~~~~~~~~~~~~~~~~~~~~~~~~~~~~~~~~~~~~ - c^2 (e_{p-3}^\top A_{p-3}^{-1} e_{p-3}) e_{1}e_{1}^\top)\big]\\
   &= (-1)^{\frac{p-3}{2}} \det \big[X-c(A_{p-3}^{-1})_{1(p-3)} (e_3e_1^\top+e_1e_3^\top)  \big]\\
&= (-1)^{\frac{p-3}{2}} \det \big[X-\{(  (-1)^{\frac{p-1}{2}} c  (e_3e_1^\top+e_1e_3^\top) \}  \big]\\
 &= (-1)^{\frac{p-3}{2}} \det \left[\begin{array}{ccc}
b & 1 & (-1)^{\frac{p+1}{2}} c  \\
1 & b & 1  \\
(-1)^{\frac{p+1}{2}} c & 1 & b  \\
\end{array}\right]\\
&= (-1)^{\frac{p-3}{2}} [b(b^2-1)-(b+(-1)^{\frac{p-1}{2}}c)-(-1)^{\frac{p-1}{2}}c(1+b(-1)^{\frac{p-1}{2}}c)]\\
 &=2c+(-1)^{\frac{p-1}{2}} b(c^2+1).
\end{align*}}

\noindent (ii) Observe that
 \begin{equation}\label{eqn:matrix_N}
    N_{b,c}(2) =\left[\begin{array}{c|c}
X(2) & e_2e_1^\top +c e_1e_{p-3}^\top\\
\hline
 e_1e_2^\top +c e_{p-3}e_1^\top & A_{p-3}\\
\end{array}\right]
\end{equation}
Since $A_{p-3}$ has property (P), by Schur complement formula and Remark \ref{evenpathdet}, we have
\begin{align*}
   \det N_{b,c}(2)&= \det A_{p-3} \det \big[X(2)-(e_2e_1^\top+c e_1e_{p-3}^\top)A_{p-3}^{-1} (e_1e_2^\top+c e_{p-3}e_1^\top)\big]\\
   &= (-1)^{\frac{p-3}{2}} \det [X(2)-\ c (A_{p-3}^{-1})_{1(p-3)}(e_1e_2^\top+e_2 e_1^\top)]\\
   &= (-1)^{\frac{p-3}{2}} \det [X(2)+(-1)^{\frac{p+1}{2}}\ c (e_1e_2^\top+e_2 e_1^\top)]\\
  & = (-1)^{\frac{p-3}{2}} \det\left[\begin{array}{cc}
b & (-1)^{\frac{p+1}{2}}c\\
(-1)^{\frac{p+1}{2}}c & b\\
\end{array}\right]\\
&=(-1)^{\frac{p-3}{2}} (b^2-c^2)\\
&=(-1)^{\frac{p-1}{2}} (c^2-1).
\end{align*} 
Next, by applying Schur complement formula and Lemma \ref{theta1:X}, we have
\begin{align*}
   \det N_{b,c}(1)=& \det \left[\begin{array}{c|c}
X(1) &  e_2 e_1^\top\\
\hline
  e_1e_2^\top & A_{p-3}\\
\end{array}\right]\\
&=\det A_{p-3} \det [X(1)- (e_1^\top A_{p-3}^{-1}e_{1}) e_2e_{2}^\top]\\
   &= \det A_{p-3} \det X(1) \\
   & =  0.
\end{align*}
and 
\begin{align*}
   \det N_{b,c}(3)=& \det \left[\begin{array}{c|c}
X(3) & c e_1e_{p-3}^\top\\
\hline
 c e_{p-3}e_1^\top & A_{p-3}\\
\end{array}\right]\\
   &=\det A_{p-3} \det [X(3)-c^2 (e_{p-3}^\top A_{p-3}^{-1}e_{p-3}) e_1e_1^\top]\\
   &= \det A_{p-3} \det X(3) \\
   & =  0.
\end{align*}
Since $X$ is non-singular, by applying Schur Complement formula and Lemma \ref{theta1:X}, we have
\begin{DispWithArrows*}
   \det N_{b,c}(4)=& \det \left[\begin{array}{c|c}
X & c e_1e_{p-4}^\top\\
\hline
 c e_{p-4}e_1^\top & A_{p-3}(1)\\
\end{array}\right]\\
   &=\det X \det [A_{p-3}(1) -c^2 (e_{1}^\top  X^{-1}e_{1}) e_{p-4}e_{p-4}^\top]\\
   &= \det X \det A_{p-3}(1)\Arrow{\rm{By Remark}~\ref{evenpathdet}}\\
   & =  0.
\end{DispWithArrows*}
Now, for $5\leq i\leq p-1$, it is clear that
\[ \det N_{b,c}(i)= \det \left[\begin{array}{c|c}
X & e_3e_{1}^\top+ c e_1e_{p-4}^\top\\
\hline
e_1 e_3^\top + c e_{p-4} e_1^\top & A_{p-3}(i-3)\\
\end{array}\right]\]
Since $X$ is non-singular, using Schur Complement formula and Lemma \ref{theta1:X}, we have
\begin{DispWithArrows*}
   \det N_{b,c}(i)=& \det X \det [A_{p-3}(i-3)- (e_1 e_3^\top + c e_{p-4} e_1^\top) X^{-1} (e_3e_{1}^\top+ c e_1e_{p-4}^\top) ]\\
   &=\det X \det [A_{p-3}(i-3) -c (e_3^\top X^{-1} e_1) e_1 e_{p-4}^\top-c (e_1^\top X^{-1} e_3) e_{p-4} e_1^\top]\\
   &= \det X \det [A_{p-3}(i-3) -c (X^{-1})_{13} (e_1 e_{p-4}^\top+ e_{p-4} e_1^\top)]\\
   &= \det X \det [A_{p-3}(i-3)+\frac{c}{b} (e_1 e_{p-4}^\top+ e_{p-4} e_1^\top)].
\end{DispWithArrows*}
Since $A_{p-3}$ yields property (P), so $A_{p-3}(i-3)$ is singular. Multiplying by a permutation matrix and applying Lemma \ref{lem:oddtridiagonal}, we can conclude that $$\det [A_{p-3}(i-3)+\frac{c}{b} (e_1 e_{p-4}^\top+ e_{p-4} e_1^\top)]=0.$$
Thus,
$\det N_{b,c}(i)=0$ for $5\leq i\leq p-1$.
Finally, by using Schur Complement formula and Lemma \ref{theta1:X}, it follows that
\begin{DispWithArrows*}
   \det N_{b,c}(p)=& \det \left[\begin{array}{c|c}
X &  e_3 e_{1}^\top\\
\hline
 c e_{1}e_3^\top & A_{p-3}(p-3)\\
\end{array}\right]\\
   &=\det X \det [A_{p-3}(1)-(e_{3}^\top  X^{-1}e_{3}) e_{1}e_{1}^\top]\\
   &= \det X \det A_{p-3}(p-3)\Arrow{\rm{By Remark}~\ref{evenpathdet}}\\
   & =  0.
\end{DispWithArrows*}
This proves the result.
\end{proof}

\begin{remark}\label{rmk:nullity_B_1}
   Let $N_{b,1}\in \mathbb{R}^{p+q-2 \times p+q-2}$ be defined as in (\ref{eqn:matrix_M}) such that $b=-1$ when $p+q-2=4l+1$ and $b= 1$ when $p+q-2=4l-1$ for some $l\in \mathbb{N}$. Then the nullity of $N_{b,1}$ is at least $2$. Moreover, $\det  N_{b,1}(i)=0$ for all $i=1,\hdots,p+q-2$.
\end{remark}
\begin{proof}
    When $p+q-2=4l+1$ for some $l\in \mathbb{N}$, let $x_1=(-1,-1,0,1,0,-1,0,1,0,\hdots,1,0)^\top$ and $x_2=(0,-1,-1,0,1,0,-1,0,1,\hdots,0,1)^\top$ be two vectors in $\mathbb{R}^{p+q-2}$. It is easy to verify that $N_{b,1}x_i=Y_{-1}x_i=0$ for $i=1,2$. Again, when $p+q-2=4l-1$ for some $l\in \mathbb{N}$, let $y_1=(-1,1,0,-1,0,1,0,-1,0,\hdots,1,0)^\top$ and $y_2=(0,-1,1,0,-1,0,1,0,-1,\hdots,0,1)^\top$ be two vectors in $\mathbb{R}^{p+q-2}$. One can verify that $ N_{b,1}y_i=0$ for $i=1,2$.  Hence, the nullity of $ N_{b,1}$ is at least 2. Therefore, by interlacing theorem, nullity of $N_{b,1}(i)$ is at least 1, for any $i=1,2,\hdots,p+q-2$. Thus, $\det  N_{b,1}(i)=0$ for all $i=1,\hdots,p+q-2$.
\end{proof}

\begin{lemma}\label{lem:det_B_for_theta}
    For odd $p \in \N_{\geq 3}$ and $b,x\in \R\setminus\{0\}$ with $b^2=1$ and $x\ne \pm 1$, let $M_{b,x}\in \mathbb{R}^{(p+q-2) \times (p+q-2)}$ be defined as
 \begin{align}\label{eqn:matrix_M_bx}
   M_{b,x} &=\left[ \begin{array}{c|c}
  N_{b,x}  & e_pe_1^\top+e_1e_{q-2}^\top  \\
   \hline
    e_1e_p^\top+e_{q-2}e_1^\top &  A_{q-2}
\end{array}\right],
\end{align}
 where $N_{b,x}\in M_{p}( \mathbb{R})$ is of the form (\ref{eqn:matrix_M}) and $e_1\in \mathbb{R}^p$, $e_{q-2}\in \mathbb{R}^{q-2}$. Then the following hold:
\begin{enumerate}[label=\upshape(\roman*)]
    \item $\det M_{b,x}=(-1)^{\frac{q-2}{2}}  \Big(2x(1+(-1)^{\frac{p+q+1}{2}}b)+(-1)^{\frac{p-1}{2}} 6b+(-1)^{\frac{q+2}{2}}2\Big)$,
   \item $\det M_{b,x}(i)=\begin{cases}(-1)^{\frac{p+q-3}{2}}(x^2+(-1)^{\frac{q+2}{2}}2x)& \text{for $i=2$,}\\
        0, & \text{Otherwise.}\\
    \end{cases}$
\end{enumerate}
\end{lemma}
\begin{proof}
 (i) Since $q$ is even, by Theorem \ref{pvpath} it follows that $A_{q-2}$ has property (P). Therefore, by Schur complement formula and Lemma \ref{lem:det_expression}, we have 
\begin{align}\label{eqn:det_B_for_r=2}
   \det M_{b,x} &=\det A_{q-2} \det \big[N_{b,x}-(e_pe_1^\top +e_1e_{q-2}^\top)A_{q-2}^{-1}(e_1e_p^\top +e_{q-2}e_1^\top)\big] \nonumber \\ 
   &=(-1)^{\frac{q-2}{2}} \det \big[N_{b,x}-(e_1^\top A_{q-2}^{-1}e_{q-2})e_pe_1^\top-(e_{q-2}^\top A_{q-2}^{-1}e_1)e_1e_p^\top\big] \nonumber \\
   &=(-1)^{\frac{q-2}{2}} \det \big[N_{b,x}-(-1)^{\frac{q}{2}}(e_pe_1^\top+e_1e_p^\top)\big] \\ 
    &=(-1)^{\frac{q-2}{2}} \det N_{b,c}~~\text{where}~ c=x+(-1)^{\frac{q+2}{2}} \\
   &=(-1)^{\frac{q-2}{2}}  \Big(2(a+(-1)^{\frac{q+2}{2}})+(-1)^{\frac{p-1}{2}} b(a^2+2a(-1)^{\frac{q+2}{2}}+2)\Big) \nonumber \\ 
   &=(-1)^{\frac{q-2}{2}}  \Big(2x(1+(-1)^{\frac{p+q+1}{2}}b)+(-1)^{\frac{p-1}{2}} 6b+(-1)^{\frac{q+2}{2}}2\Big)\nonumber.
\end{align}   
(ii) It is easy to see that 
\begin{align*}
 M_{b,x}(1)=\left[ \begin{array}{c|c}
   N_{b,x}(1)  & e_{p-1}e_1^\top\\
   \hline
   e_1e_{p-1}^\top &  A_{q-2}
\end{array}\right]~\text{and}~
M_{b,x}(p)=\left[ \begin{array}{c|c}
   N_{b,x}(p)  & e_1e_{q-2}^\top \\
   \hline
   e_{q-2}e_1^\top  &  A_{q-2}
\end{array}\right].
 \end{align*}
Since $q$ is even, by Lemma \ref{lem:det_one_entry_even_path} and Lemma \ref{lem:det_expression}, it follows that
\begin{align*}
\det M_{b,x}(1)=\det A_{q-2} \det  N_{b,x}(1)=0, ~~\text{and}~~ \det M_{b,x}(p)=\det A_{q-2} \det  N_{b,x}(p)=0.   
\end{align*}

Now, for $i=2,3,\hdots,p-1$, we have 
\begin{align*}
 M_{b,x}(i)=\left[ \begin{array}{c|c}
   N_{b,x}(i)  &  e_{p-1}e_1^\top+ e_1e_{q-2}^\top \\
   \hline
   e_1e_{p-1}^\top +e_{q-2}e_1^\top &  A_{q-2}
\end{array}\right].
 \end{align*}
Similar to find $\det B$, by equation (\ref{eqn:det_B_for_r=2}), we have 
\begin{align*}
   \det M_{b,x}(i)=(-1)^{\frac{q-2}{2}} \det N_{b,c}(i),~\text{where}~c=x+(-1)^{\frac{q+2}{2}}.
\end{align*}
 Now, by using Lemma \ref{lem:det_expression}, we have 
$$\det M_{b,x}(2)=(-1)^{\frac{q-2}{2}}\det N_{b,c}(2)=(-1)^{\frac{q-2}{2}}(-1)^{\frac{p-1}{2}}(x^2+(-1)^{\frac{q+2}{2}}2x),$$
and  $\det M_{b,x}(i)=(-1)^{\frac{q-2}{2}} \det N_{b,c}(i)=0$ for $i=3,\hdots,p-1$.

Again, for $i=p+2,\hdots,p+q-3$, one can check that 
\begin{align*}
 M_{b,x}(i)=\left[ \begin{array}{cc}
  N_{b,x}  & e_pe_1^\top + e_1e_{q-2}^\top  \\
  e_1e_p^\top +e_{q-2}e_1^\top &  A_{q-2}(i)
\end{array}\right]
  =\left[ \begin{array}{cc|c}
    N_{b,x}  & e_pe_1^\top & e_1e_{q-i-2}^\top \\
   e_1e_p^\top & A_{i-1} & \0 \\
   \hline
   e_{q-i-2}e_1^\top & \0 & A_{q-i-2}
\end{array}\right].
 \end{align*}

When $i$ is even, $(q-i-2)$ is even and hence by Lemma \ref{lem:det_one_entry_even_path}, we have 
\begin{align}\label{eqn:det_B(j)_r=2}
   \det M_{b,x}(i)&= \det A_{q-i-2} \det \left[ \begin{array}{cc}
   N_{b,x}  & e_pe_1^\top\\
   e_1e_p^\top & A_{i-1}  
\end{array}\right]=(-1)^{\frac{q-i-2}{2}}\det \left[ \begin{array}{cc}
  N_{b,x}  & e_pe_1^\top\\
   e_1e_p^\top & A_{i-1}  
\end{array}\right].
\end{align}
By Lemma \ref{lem:det_expression}, it follows that $\det N_{b,x}=2x+(-1)^{\frac{p-1}{2}} b(x^2+1) \neq 0$. Therefore, by Schur complement formula, we have
\begin{align}\label{eqn:det_N_b,2(i)_r=2}
 \det \left[ \begin{array}{cc}
  N_{b,x}  & e_pe_1^\top\\
   e_1e_p^\top & A_{i-1}  
\end{array}\right] &= \det N_{b,2} \det[A_{i-1}-(e_p^\top N_{b,x}^{-1}e_p)e_1e_1^\top] \nonumber \\ 
 &= \det N_{b,x} \det[A_{i-1}-(N_{b,2}^{-1})_{pp}e_1e_1^\top]\nonumber \\
 &= \det N_{b,2} \det A_{i-1} \nonumber \\
 &=0.
\end{align}
Thus, from (\ref{eqn:det_B(j)_r=2}), we have $\det  M_{b,x}(i)=0$ for even $i=p+2,\hdots,p+q-3$.

When $i$ is odd, multiplying $B(i)$ by a suitable permutation matrix $P$, we have 

\begin{align*}
 PM_{b,x}(j)P^\top=\ =\left[ \begin{array}{cc|c}
    N_{b,x}  & e_pe_1^\top & e_1e_{q-i-2}^\top \\
   e_1e_p^\top & A_{q-i-2} & \0 \\
   \hline
   e_{q-i-2}e_1^\top & \0 & A_{i-1}
\end{array}\right].
 \end{align*}
Since $i$ is odd, by Theorem \ref{pvpath} it follows that $A_{i-1}$ has property (P). Therefore, by Schur complement formula, we have 
\begin{align*}
   \det M_{b,x}(i)=\det (PB(i)P^\top)&= \det A_{i-1} \det \left[ \begin{array}{cc}
  N_{b,x}  & e_pe_1^\top \\
   e_1e_p^\top & A_{q-i-2}
\end{array}\right].
\end{align*}
 
Since $i$ is odd and $q$ is even, $\det A_{q-i-2}=0$. Proceeding similar to (\ref{eqn:det_N_b,2(i)_r=2}), we have  
\begin{align*}
   \det M_{b,x}(i)&= (-1)^{\frac{j-1}{2}} \det \left[ \begin{array}{cc}
   N_{b,2}  & e_pe_1^\top \\
   e_1e_p^\top & A_{q-i-2}
\end{array}\right]=0.
\end{align*}

Thus, $\det M_{b,x}(i)=0$ for odd $i=p+2,\hdots,p+q-3$.

Again, for $i=p+1$ and $p+q-2$, it is easy to see that 
\begin{align*}
  M_{b,x}(p+1)=\left[ \begin{array}{c|c}
   N_{b,x}  & e_1e_{q-3}^\top \\
   \hline
  e_{q-3}e_1^\top  &  A_{q-3}
\end{array}\right]~\text{and}~
 M_{b,x}(p+q-2)=\left[ \begin{array}{c|c}
 N_{b,x}  & e_pe_1^\top \\
   \hline
   e_1e_p^\top &  A_{q-3}
\end{array}\right].
 \end{align*}

By Lemma \ref{lem:det_expression}, it follows that $\det N_{b,x}=2x+(-1)^{\frac{p-1}{2}} b(x^2+1) \neq 0$. Therefore, by Schur complement formula, we have

\begin{align*}
 \det M_{b,x}(p+1) &= \det N_{b,x} \det[A_{q-3}-(e_1^\top N_{b,x}^{-1}e_1)e_{q-3}e_{q-3}^\top] \\ 
 &= \det N_{b,x} \det[A_{q-3}-(N_{b,2}^{-1})_{11}e_{q-3}e_{q-3}^\top]\\
 &= \det N_{b,2} \det A_{q-3}\\
 &=0
\end{align*}
and 
\begin{align*}
 \det M_{b,x}(p+q-2) &= \det N_{b,x} \det[A_{q-3}-(e_p^\top N_{b,x}^{-1}e_p)e_1e_1^\top] \\ 
 &= \det N_{b,x} \det[A_{q-3}-(N_{b,x}^{-1})_{pp}e_1e_1^\top]\\
 &= \det N_{b,x} \det A_{q-3}\\
 &=0.
\end{align*}
\end{proof}
Now, we are ready to give the proof of the main results of this subsection. First, we prove that the graph $\theta(p,q,2)$ has property (P) in the following theorem.

\begin{theorem}\label{thm:theta_q=2}
Let $p,q\in \mathbb{N}$ such that $p\geq 3$ is odd and $q\geq 4$ is even. Then the graph $\theta(p,q,2)$ on $n=p+q-2$ vertices has property (P).
\end{theorem}
\begin{proof}
Consider the labelling of the graph $\theta(p,q,2)$ as in Figure \ref{theta graph}. We will find a non-singular matrix $B\in S(\theta(p,q,2))$ such that $P_\nu(B)=n$, that is, each principal minor of order $n-1$ of $B$ is zero. Consider $B=M_{b,a}$,
 where $M_{b,a}$ is of the form in \ref{eqn:matrix_M_bx} with $a=2$ when $\frac{q+2}{2}$ is odd,  $a=-2$ when $\frac{q+2}{2}$ is even; $b=-1$ when $p+q-2=4l+1$ and $b= 1$ when $p+q-2=4l-1$ for some $l\in \mathbb{N}$. 

 Now, for given $a$ and $b$, by Lemma \ref{lem:det_B_for_theta}, it follows that 
\begin{align*}
 \det B=(-1)^{\frac{q-2}{2}}  \Big(2a(1+(-1)^{\frac{p+q+1}{2}}b)+(-1)^{\frac{p-1}{2}} 6b+(-1)^{\frac{q+2}{2}}2\Big) \neq 0,  
\end{align*}
 and $\det B(i)=0$ for any $i=1,\hdots,n$. This completes the proof. 
\end{proof}
 
In the following theorem, we prove that the graph $\theta(p,q,r)$ has property (P) when at least two of $p,q$ and $r$ are even.

\begin{theorem}\label{thm:main_theta}
Let $\theta(p,q,r)$ be the graph on $n=p+q+r-4$ vertices. If at least two of $p,q$ and $r$ are even, then $\theta(p,q,r)$ has property (P).
\end{theorem}
\begin{proof}
Let $\theta(p,q,r)$ be the graph on 
$n=p+q+r-4$ vertices, as labelled in Figure \ref{theta graph}. Now, consider the following two cases.

{\bf Case I}: Let $p,q$ and $r$ are all even. Since $\theta(p,q,r)$ does not contain an odd cycle, it is a bipartite graph. Moreover, $M=\{(1,2),(3,4),\hdots,(p+q-3,p+q-2),(p+q-1,p+q), \hdots,(p+q+r-5,p+q+r-4)\}$ is a perfect matching of $\theta(p,q,r)$. Hence, by Theorem 3.1 of \cite{SHARMA2025}, it follows that the graph $\theta(p,q,r)$ has property (P).\\

{\bf Case II}: Let two of $p,q,r$ be even. Without loss of generality, assume that $p$ is odd and 
$q\geq r$. By Theorem \ref{thm:theta_q=2},
$\theta(p,q,2)$ has property (P) and hence we may assume that $q\geq r\geq 4$. Consider the matrix $B\in S(\theta(p,q,r))$ as follows

\begin{align*}
B=\left[ \begin{array}{c|c}
  N_{b,1}  & ae_1 e_1^\top+d e_p e_{r-2}^\top \\
   \hline
   ae_1 e_1^\top+ d e_{r-2} e_{p}^\top &  A_{r-2}
\end{array}\right], 
 \end{align*}
 where $a,d\in \mathbb{R}\setminus \{0\}$, $N_{b,1}\in M_{(p+q-2)\times (p+q-2)}(\mathbb{R})$ is of the form (\ref{eqn:matrix_M}) with $b=-1$ when $p+q-2=4l+1$ and $b= 1$ when $p+q-2=4l-1$ for some $l\in \mathbb{N}$, and $A_{r-2}$ is the adjacency matrix of $P_{r-2}$.

 Since $A_{r-2}$ is non singular, using the Schur complement formula,  Remark \ref{evenpathdet} and Lemma \ref{lem:det_B_for_theta}, we have 
\begin{equation}
\begin{split}
\label{detB}
   \det (B)&=\det A_{r-2} \det \big[ N_{b,1}- (ae_1 e_1^\top+ d e_{p} e_{r-2}^\top)A_{r-2}^{-1}(ae_1 e_1^\top+d e_{r-2} e_{p}^\top)\big]\\
   &=(-1)^{\frac{r-2}{2}} \det \big[ N_{b,1}-ad (e_{1}^\top A_{r-2}^{-1} e_{r-2}) e_1 e_p^\top-ad (e_{r-2}^\top A_{r-2}^{-1} e_1) e_p e_1^\top \big]\\
   &=(-1)^{\frac{r-2}{2}} \det \big[N_{b,1}-(-1)^{\frac{r}{2}}ad(e_1e_p^\top+ e_pe_1^\top)\big]\\
  &= (-1)^{\frac{r-2}{2}} \det M_{b,(-1)^{\frac{r+2}{2}} ad}\\
   &= (-1)^{\frac{r-2}{2}} (-1)^{\frac{q-2}{2}} \big[(-1)^{\frac{r+2}{2}} 2ad (1+(-1)^{\frac{p+q+1}{2}} b)+(-1)^{\frac{p-1}{2}} b (a^2 d^2 +2) +(-1)^{\frac{q+2}{2}} 2 \big]\\
   &=(-1)^{\frac{q-2}{2}} 2ad +(-1)^{\frac{p-1}{2}} 2abd +(-1)^{\frac{p+q+r-1}{2}} a^2 b d^2 + (-1)^{\frac{p+q+r-1}{2}} 2b +(-1)^{\frac{r-2}{2}} 2.
   \end{split}
\end{equation}

It is easy to see that,
\begin{align*}
 \det B(1)=\det \left[ \begin{array}{c|c}
   N_{b,1}(1)  & de_{p-1} e_{r-2}^\top \\
   \hline
   d e_{r-2} e_{p-1}^\top &  A_{r-2}
\end{array}\right].
 \end{align*}
Since $r$ is even, by Remark \ref{evenpathdet} and Schur Complement formula, it follows that
\begin{align*}
\det B(1)=\det A_{r-2} \det \big[ N_{b,1}(1) - d^2 (e_{r-2}^\top A_{r-2}^{-1} e_{r-2}) e_{p-1}e_{p-1}^\top \big]
=0   
\end{align*}
Now, for $2\leq i \leq p-1$, we have 
\begin{equation}
\begin{split} \label{detB2}
\det B(i)&=\det \left[ \begin{array}{c|c}
   N_{b,1}(i)  & a e_1 e_1^\top +d e_{p-1} e_{r-2}^\top \\
   \hline
   ae_1 e_1^\top+ d e_{r-2} e_{p-1}^\top &  A_{r-2}
\end{array}\right]\\
&=\det A_{r-2} \det \big[ N_{b,1}(i)- (ae_1 e_1^\top+ d e_{p-1} e_{r-2}^\top)A_{r-2}^{-1}(ae_1 e_1^\top+d e_{r-2} e_{p-1}^\top)\big]\\
   &=(-1)^{\frac{r-2}{2}} \det \big[ N_{b,1}(i
   )-ad (e_{1}^\top A_{r-2}^{-1} e_{r-2}) e_1 e_{p-1}^\top-ad (e_{r-2}^\top A_{r-2}^{-1} e_1) e_{p-1} e_1^\top \big]\\
   &=(-1)^{\frac{r-2}{2}} \det \big[N_{b,1}(i)-(-1)^{\frac{r}{2}}ad(e_1e_{p-1}^\top+ e_{p-1}e_1^\top)\big]\\
   &= \begin{cases}
       (-1)^{\frac{p-1}{2}} ad         \{(-1)^{\frac{r+q}{2}} ad+2\}, & \text{for $i=2$},\\
       0, & \text{otherwise}.
   \end{cases}
   \end{split}
 \end{equation}
Also,
\begin{align*}
\det B(p)&=\det \left[ \begin{array}{c|c}
   N_{b,1}(p)  & a e_1 e_1^\top \\
   \hline
   a e_1 e_1^\top &  A_{r-2}
\end{array}\right]\\
&=\det A_{r-2} \det \big[ N_{b,1}(p) - d^2 (e_{1}^\top A_{r-2}^{-1} e_{1}) e_{1}e_{1}^\top \big]
=0  
\end{align*}
Again, for $p+1\leq i \leq p+q-2$, using the Schur complement formula, Remark \ref{evenpathdet} and Lemma \ref{lem:det_B_for_theta}, we have 
\label{eqn:det_B_theta_q>r}
\begin{align*}
   \det B(i)&=\det \left[ \begin{array}{c|c}
  N_{b,1}(i)  & ae_1 e_1^\top+d e_p e_{r-2}^\top \\
   \hline
   ae_1 e_1^\top+ d e_{r-2} e_{p}^\top &  A_{r-2}
\end{array}\right] \\
\end{align*}
\begin{align*}
   &=\det A_{r-2} \det \big[ N_{b,1}(i)- (ae_1 e_1^\top+ d e_{p} e_{r-2}^\top)A_{r-2}^{-1}(ae_1 e_1^\top+d e_{r-2} e_{p}^\top)\big]\\
   &=(-1)^{\frac{r-2}{2}} \det \big[ N_{b,1}(i)-ad (e_{1}^\top A_{r-2}^{-1} e_{r-2}) e_1 e_p^\top-ad (e_{r-2}^\top A_{r-2}^{-1} e_1) e_p e_1^\top \big]\\
   &=(-1)^{\frac{r-2}{2}} \det \big[N_{b,1}(i)-(-1)^{\frac{r}{2}}ad(e_1e_p^\top+ e_pe_1^\top)\big]\\
   &= (-1)^{\frac{r-2}{2}} \det M_{b,(-1)^{\frac{r+2}{2}} ad}(i)\\
   &=0
\end{align*}
It is easy to see that, 
\[
\det  B(p+q-1)=\det \left[ \begin{array}{c|c}
   N_{b,1}  & d e_p e_{r-3}^\top \\
   \hline
   de_{r-3} e_p^\top &  A_{r-2}(1)
\end{array}\right]=\det \Bigg(\begin{bmatrix}
     N_{b,1} & \textbf{0}\\
     \textbf{0} & A_{r-2}(1)
\end{bmatrix}+ UV^\top \Bigg),
\]
where $U=\begin{bmatrix}
    \sqrt{d}e_p & \sqrt{d} e_{p+q+r-5}
\end{bmatrix}$ and $V=\begin{bmatrix}
  \sqrt{d} e_{p+q+r-5} & \sqrt{d} e_{p}  
\end{bmatrix}$. Observe that, by Lemma \ref{rmk:nullity_B_1}, nullity$(N_{b,1})\geq 2$, for $b= (-1)^{\frac{p+q-1}{2}}$. In the rest of the proof we consider $b= (-1)^{\frac{p+q-1}{2}}$. Since $A_{r-2}$ has property (P), $\det A_{r-2}(1)=0$. Thus, the $(p+q+r-5)\times (p+q+r-5)$ block diagonal matrix $$\begin{bmatrix}
     N_{b,1} & \textbf{0}\\
     \textbf{0} & A_{r-2}(1)
\end{bmatrix}$$
has nullity at least $3$. Therefore, by Lemma \ref{lem:nullity_B_1}, it follows that $$\det B(p+q-1)=0.$$ 

Now, for $p+q\leq j \leq p+q+r-5$, we see that 
\begin{align*}
   B(j)&=\det \left[ \begin{array}{c|c}
  N_{b,1}  & a e_1 e_1^\top+d e_p e_{r-3}^\top \\
   \hline
   ae_1 e_1^\top+ d e_{r-3} e_{p}^\top &  A_{r-2}(j-p-q+2)
\end{array}\right] 
\end{align*}
Taking into account the new index partition $\{1,\ldots,j-1\}\cup \{j+1,\ldots, p+q+r-5 \}$ of the matrix $B(j)$, we get

\begin{align*}
 B(j)=\left[ \begin{array}{c|c}
   D & d e_p e_{r-j-2}^\top \\
   \hline
   de_{r-j-2} e_p^\top &  A_{r-j-2}
\end{array}\right], ~\text{where}~ D=\left[ \begin{array}{c|c}
    N_{b,1}  & a e_1 e_1^\top \\
    \hline
   a e_1 e_1^\top & A_{j-1}
\end{array}\right].
 \end{align*}

When $j$ is even, $r-j-2$ is even and hence by Schur Complement Formula, we have 
\begin{align*}
   \det B(j)&= \det A_{r-j-2} \det \left[ D- d^2 (e_{r-j-2} A_{r-j-2}^{-1} e_{r-j-2}) e_p e_p^\top    \right]\\
   &=(-1)^{\frac{r-j-2}{2}}\det D\\
  &=(-1)^{\frac{r-j-2}{2}}\det \Bigg(\left[ \begin{array}{c|c}
    N_{b,1}  & \textbf{0} \\
    \hline
  \textbf{0} & A_{j-1}
\end{array}\right]+XY^\top  \Bigg),
\end{align*}
where $X=\begin{bmatrix}
 \sqrt{a}e_1 & \sqrt{a} e_{p+q-1}  
\end{bmatrix}$ and $Y=\begin{bmatrix}
 \sqrt{a}e_{p+q-1} & \sqrt{a} e_{1}  
\end{bmatrix}$. Since $j-1$ is odd, $\det A_{j-1}=0$, so
\[\text{nullity}\Bigg(\left[ \begin{array}{c|c}
    N_{b,1}  & \textbf{0} \\
    \hline
  \textbf{0} & A_{j-1}
\end{array}\right]\Bigg)\geq 3,\] by Lemma 
\ref{lem:nullity_B_1}, $\det D=0=\det B(j)$.\\

When $j$ is odd, multiplying $B(j)$ by a suitable permutation matrix $P$, we have 
\begin{align*}
 PB(j)P^\top=\left[ \begin{array}{c|c}
   D^{\prime} & ae_1 e_1^\top \\
   \hline
   a e_1 e_1^\top &  A_{j-1}
\end{array}\right], ~\text{where}~ D=\left[ \begin{array}{c|c}
    N_{b,1}  & d e_p e_{r-j-2}^\top \\
    \hline
   d e_{r-j-2} e_p^\top & A_{r-j-2}
\end{array}\right].
 \end{align*}
Since $j$ is odd, by Theorem \ref{pvpath} it follows that $A_{j-1}$ has property (P). Therefore, by Schur Complement Formula, we have 
\begin{align*}
   \det B(j)=\det (PB(j)P^\top)&= \det A_{j-1} \det D^{\prime}= (-1)^{\frac{j-1}{2}} \det \Bigg( \begin{bmatrix}
     N_{b,1} & \textbf{0}\\
     \textbf{0} & A_{r-j-2}
   \end{bmatrix}+ UV^\top\Bigg),
\end{align*}
where $U=\begin{bmatrix}
    \sqrt{d}e_p & \sqrt{d} e_{r-j-2}
\end{bmatrix}$ and $V=\begin{bmatrix}
  \sqrt{d} e_{r-j-2} & \sqrt{d} e_{p}  
\end{bmatrix}$. Since $j$ is odd and $r$ is even, $\det A_{r-j-2}=0$. Therefore, by Lemma 
\ref{lem:nullity_B_1}, we have
\begin{align*}
 \det B(j)=0 ~~\text{for}~~ p+q\leq j\leq p+q+r-5.   
\end{align*}

Now,
\begin{align*}
\det B(p+q+r-4)=\det \left[ \begin{array}{c|c}
 N_{b,1}  & a e_1 e_1^\top \\
   \hline
   a e_1 e_1^\top &  A_{r-3}
\end{array}\right]= \det \Bigg(\left[ \begin{array}{c|c}
 N_{b,1}  & \textbf{0} \\
   \hline
   \textbf{0} &  A_{r-3}
\end{array}\right]+ X Y^\top \Bigg),
 \end{align*}
where $X=\begin{bmatrix}
 \sqrt{a}e_1 & \sqrt{a} e_{p+q-1}  
\end{bmatrix}$ and $Y=\begin{bmatrix}
 \sqrt{a}e_{p+q-1} & \sqrt{a} e_{1}  
\end{bmatrix}$. Since $r$ is even, $\det A_{r-3}=0$. Therefore,
\[\rm{nullity}\Bigg(\left[ \begin{array}{cc}
   N_{b,1}  & \textbf{0} \\
 \textbf{0} &  A_{r-3}
\end{array}\right]\Bigg)\geq 3.\]
Hence, by Lemma \ref{lem:nullity_B_1}, it follows that 
\[\det  B(p+q+r-4)=0.\]
Thus, for $1\le i\le p+q+r-4$, we have
\begin{align}\label{eq:det_B(i)}
\det B(i) &= \begin{cases}
       (-1)^{\frac{p-1}{2}} ad         \{(-1)^{\frac{r+q}{2}} ad+2\} & \text{for $i=2$},\\
       0 & \text{otherwise}. 
    \end{cases}   
\end{align}

Therefore, by equations (\ref{detB}) and (\ref{eq:det_B(i)}), it follows that $\theta(p,q,r)$ has property (P) if the following equations have solution for $p$ odd and $q,r$ even:
\begin{equation}\label{theta1maineq}
\begin{split}
   & (-1)^{\frac{q-2}{2}} 2ad +(-1)^{\frac{p-1}{2}} 2abd +(-1)^{\frac{p+q+r-1}{2}} a^2 b d^2 + (-1)^{\frac{p+q+r-1}{2}} 2b +(-1)^{\frac{r-2}{2}} 2 \neq 0,\\
  & (-1)^{\frac{r+q}{2}} ad+2=0 ,\\ 
   & b= \begin{cases}
       1 & \text{if $p+q=4l+1$},\\
       -1 & \text{if $p+q=4l-1$}.
   \end{cases} 
   \end{split}
\end{equation}
 It is easy to see that the complete solution set of the equations in (\ref{theta1maineq}) is given by
\[\mathcal{S}=
\left\{
(a,b,d)\in\mathbb{R}^3:
\begin{array}{l}
ad=-2(-1)^{\frac{r+q}{2}},~
b=(-1)^{\frac{p+q-1}{2}}
\end{array}
\right\}.
\]

Thus, $\theta(p,q,r)$ has property (P) when two of $p, q$ and $r$ be even.   
\end{proof}

\subsection{Exactly two are odd}

In this subsection, we show that the bicyclic graph $\theta(p,q,r)$ has property (P) when exactly two of the parameters are odd. Before proving the main result of this subsection, we state and prove a few auxiliary lemmas.

\begin{lemma} \label{theta2:lemma1}
For $p\in \N_{\geq 3}$ and $a\in \R$, let $W_a:=A_{p-1}+ae_1e_1^\top$, where $A_{p-1}$ is the adjaency matrix of $P_{p-1}$. 
Then, we have the following: 

\begin{tasks}[label=\upshape(\roman*)](2)
  \task $\det W_a =\begin{cases}
       (-1)^{\frac{p-1}{2}}, ~p~ \text{odd},\\
        (-1)^{\frac{p-2}{2}} a, ~p~ \text{even},
    \end{cases}$
  \task $\det W_a (1) =\begin{cases}
       0, ~p~ \text{odd},,\\
       (-1)^{\frac{p-2}{2}}, ~p~ \text{even},
    \end{cases}$
  \task  $~\det W_a (p-1) =\begin{cases}
        (-1)^{\frac{p-3}{2}} a, ~p~ \text{odd},\\
        (-1)^{\frac{p-2}{2}}, ~p~ \text{even},
    \end{cases}$
  \task $~(W_a^{-1})_{11} =\begin{cases}
        0, ~p~ \text{odd},\\
       \frac{1}{a}, ~p~ \text{even},
    \end{cases}$
   \task $ (W_a^{-1})_{(p-1)(p-1)} =\begin{cases}
        -a, ~p~ \text{odd},\\
        \frac{1}{a}, ~p~ \text{even},
    \end{cases}$
    \task $~(W_a^{-1})_{1(p-1)} =\begin{cases}
        (-1)^{\frac{p+1}{2}}, ~p~ \text{odd},\\
       \frac{1}{a} (-1)^{\frac{p-2}{2}}, ~p~ \text{even}.
    \end{cases}$
\end{tasks}
\end{lemma}
\begin{proof}
\begin{enumerate}[label=(\roman*)]
    \item \label{item(i)}
        Let
$f_k = \det((W_a)_k)$ 
where $(W_a)_k$ is the leading $k \times k$ principal submatrix of $W_a$. Observe that, $f_1=a$ and $f_2=-1$.\\
Using the recurrence relation
for the determinant of a tridiagonal matrix, we obtain
\[
\begin{aligned}
f_{p-1}
&= -f_{p-3}\\
&= (-1)^2 f_{p-5}\\
&\quad \vdots\\
&= \begin{cases}
(-1)^{\frac{p-2}{2}} f_2, & \text{if $p$ odd},\\
(-1)^{\frac{p-2}{2}} f_1, & \text{if $p$ even},  
\end{cases}\\
&= \begin{cases}
(-1)^{\frac{p-1}{2}}, & \text{if $p$ odd},\\
(-1)^{\frac{p-2}{2}}a, & \text{if $p$ even}.  
\end{cases}\end{aligned}
\]
    \item We can see that $W_a(1)=A_{p-2}$, and the result follows.

    \item Again $\det W_a(p-1)=f_{p-2}$. Following the same method as $(i)$ we obtain the result.

    \item Using Remark~\ref{rem::inverse-diagonal-entries-zero} and the results of $(i)$ and $(ii)$, we obtain 
    \[\begin{aligned}
    (W_a)^{-1}_{11} &= \frac{\det (W_a(1))}{\det (W_a)}\\
     &= \begin{cases}
     0, & \text{$p$ odd},\\
         \frac{(-1)^{\frac{p-2}{2}}}{(-1)^{\frac{p-2}{2}}a},& \text{$p$ even},
     \end{cases} \\
     &=\begin{cases}
     0, & \text{$p$ odd},\\
         \frac{1}{a}, &\text{$p$ even}.
     \end{cases} 
    \end{aligned}\\
        \]

    \item By Remark~\ref{rem::inverse-diagonal-entries-zero}, we know that 
    \[
        (W_a)^{-1}_{(p-1)(p-1)} = \frac{\det (W_a(p-1))}{\det (W_a)}.
    \]
    Notice that $W_a(p-1)$ is again of the form $W_a$ of size $p-2$. Hence, by using item \ref{item(i)} of the current lemma, we get 
    \[
        (W_a)^{-1}_{(p-1)(p-1)} =\begin{cases}
            \frac{(-1)^{\frac{p-3}{2}} a}{(-1)^{\frac{p-1}{2}}} = -a, & \text{ when $p$ is odd},\\
            \vspace*{-0.3cm}\\
            \frac{(-1)^{\frac{p-2}{2}}}{(-1)^{\frac{p-2}{2}}a} = \frac{1}{a}, & \text{ when $p$ is even}.
        \end{cases} 
    \]
    \item By Remark~\ref{rem::inverse-diagonal-entries-zero}, we know that 
    \[
        (W_a)^{-1}_{(1(p-1)} = \frac{\det (W_a(1|p-1))}{\det (W_a)}.
    \]
    Notice that $W_a(1|p-1)$ is a upper triangular matrix with diagonal entries $1$. so $\det (W_a(1|p-1))=1$. Using the result $(ii)$ the result follows.
\end{enumerate}

\end{proof}

\begin{lemma} \label{theta2:lemma2}
  For odd $p\in \N_{\geq 5}$ and $x,y \in\R\setminus\{0\}$, define  $Z_{x,y}\in \R^{p-1 \times p-1}$ by 
  \begin{align*}
  Z_{x,y} :=\left[\begin{array}{cc|cccc}
x & 1 &  &   & &y\\
1 & 0 & 1 &   & & \\
\hline
 & 1 & 0 & 1 & & \\
& & 1 & 0 & \ddots &  \\
 &  & & \ddots & \ddots & 1 \\
y &   & &  & 1 & 0\\
\end{array}\right].
\end{align*}
Then \begin{enumerate}[label=\upshape(\roman*)]
    \item $\det Z_{x,y}=(-1)^{\frac{p-1}{2}} (1+(-1)^{\frac{p+1}{2}}y)^2$.
    \item $\det Z_{x,y}(i)=\begin{cases}
       (-1)^{\frac{p-3}{2}}x, & \text{for $i$ even,} \\
       0, & \text{for $i$ odd.}
    \end{cases}$
\end{enumerate}
\end{lemma}

\begin{proof}
Let $B:=\begin{bmatrix}
        x&1\\
        1&0
    \end{bmatrix}$, so that
{\renewcommand{\arraystretch}{1.3}\[
    Z_{x,y}=\left[\begin{array}{c|c}
B & ye_1 e_{p-3}^\top +e_2 e_1^\top\\
\hline
y e_{p-3} e_1^\top +e_1 e_2^\top & A_{p-3}\\
\end{array}\right].
\]}
We know that $A_{p-3}$, which denotes the adjacency matrix of the even path $P_{p-3}$,   yields property (P). We use Remark \ref{rem::inverse-diagonal-entries-zero} and \ref{evenpathdet} frequently in the following.

\begin{enumerate}[label=\upshape(\roman*)]
    \item 
        By Schur complement formula, we have 
         \begin{align*}
           \det Z_{x,y}&= \det A_{p-3} \det [B-(ye_1 e_{p-3}^\top +e_2 e_1^\top) A_{p-3}^{-1} (y e_{p-3} e_1^\top +e_1 e_2^\top)]\\
           &= (-1)^{\frac{p-3}{2}} \det [B- y(e_1^\top A_{p-3}^{-1} e_{p-3})(e_1e_2^\top +e_2 e_1^\top )]\\
           &= (-1)^{\frac{p-3}{2}} \det [B+ (-1)^{\frac{p+1}{2}} y (e_1e_2^\top +e_2 e_1^\top )]\\
           &= (-1)^{\frac{p-3}{2}} \det \begin{bmatrix}
             x & 1+ (-1)^{\frac{p+1}{2}} y\\
             1+ (-1)^{\frac{p+1}{2}} y & 0
           \end{bmatrix}\\
           &=(-1)^{\frac{p-1}{2}} (1+(-1)^{\frac{p+1}{2}}y)^2.
         \end{align*} 
    \item 
        Observe that $Z_{x,y}(1)= A_{p-2}$ is the adjacency matrix of the odd path. Hence $\det Z_{x,y}(1)=0$. Now for $2\leq i \leq p-1$, we consider the partition of the indices as $\{1,\ldots,i-1\}\cup \{i+1,\ldots, p-1\}$. This leads the matrix to the following form:{\renewcommand{\arraystretch}{1.3} \begin{align*}
            Z_{x,y}(i) =
            \left[\begin{array}{c|c}
            W_x & y e_1 e_{p-i-1}^\top\\
            \hline
            y e_{p-i-1} e_1^\top & A_{p-i-1}
            \end{array}\right],\quad \text{where}~ W_x:= Z_{x,y}[1,\cdots,i-1].
        \end{align*}}
From Lemma \ref{theta2:lemma1}, we can see that $W_x$ is nonsingular. Thus, by the Schur complement formula, we have the following.
        \begin{DispWithArrows*}
         \det Z_{x,y}(i)&= \det W_x~ \det [A_{p-i-1}-y^2 (e_1^\top W_x^{-1} e_1) e_{p-i-1} e_{p-i-1}^\top]  \Arrow{By Lemma~\ref{lemma:detA(i)=det(A)}}\\
            \det Z_{x,y}(i)&= (-1)^\frac{i-2}{2}x ~ \det (A_{p-i-1}) \\
          &= \begin{cases}
              (-1)^\frac{i-2}{2}x ~ (-1)^{\frac{p-i-1}{2}}= (-1)^{\frac{p-3}{2}} x , & \text{when } i \text{ is even}\\
              0, & \text{ when $i$ is odd}.
          \end{cases}
        \end{DispWithArrows*}
\end{enumerate}
 This completes the proof.
\end{proof}

\begin{lemma}\label{theta2:lemma3}
For odd $p,q\in \N_{\geq 3}$ and $a, b, c, d\in \R\setminus \{0\}$, let $Y_{a,b,c,d}\in M_{p+q-2}(\R)$ be defined by
\[
    Y_{a,b,c,d}=\begin{bmatrix}
        (W_a)_{p-1} & \vline& \hspace*{-0.5cm} \begin{matrix}
            d & & c\\
            & & \\
            1 & &
        \end{matrix}\\
        \hline
        \begin{matrix}
            d & & 1\\
            & & \\
            c & & 
        \end{matrix} & \vline & (W_b)_{q-1}
    \end{bmatrix}
\]
Then the following are true: 
\begin{enumerate}[label=\upshape(\roman*)]
    \item $\det Y_{a,b,c,d}=(-1)^{\frac{p+q-2}{2}} (1+(-1)^{\frac{p+q}{2}}c)^2$.
    \item $\det Y_{a,b,c,d}(i)=\begin{cases}
        0, & \text{for $i$ odd},\\
        (-1)^{\frac{p+q}{2}} (a+bc^2+(-1)^{\frac{q+3}{2}} 2cd), & \text{for $i$ even with $~2\leq i \leq p-1$},\\
        (-1)^{\frac{p+q}{2}} (a+b+(-1)^{\frac{p+3}{2}} 2d), & \text{for $i$ even with $~p+1\leq i \leq p+q-2$}. 
    \end{cases}$
\end{enumerate}
\end{lemma}
\begin{proof}
Notice that
{\renewcommand{\arraystretch}{1.3}\[
    Y_{a,b,c,d}=\left[\begin{array}{c|c}
W_a & de_1 e_{1}^\top +c e_1 e_{q-1}^\top+e_{p-1}e_1^\top\\
\hline
de_1 e_{1}^\top +c e_{q-1} e_1^\top+e_1 e_{p-1}^\top & W_b\\
\end{array}\right].
\]}

\begin{enumerate}[label=\upshape(\roman*)]
    \item By Lemma \ref{theta2:lemma1} $(a)$, we can say both $W_a$ and $W_b$ are nonsingular. Hence, using Schur complement formula and results of Lemma \ref{theta2:lemma1}, we get
\begin{equation*}
    \begin{split}
     \det Y_{a,b,c,d} =& \det W_b \det[W_a- (de_1 e_{1}^\top +c e_1 e_{q-1}^\top+e_{p-1}e_1^\top) W_b^{-1}(de_1 e_{1}^\top +c e_{q-1} e_1^\top+e_1 e_{p-1}^\top)]\\
 =& (-1)^{\frac{q-1}{2}} \det[W_a-\{2cd (W_b^{-1})_{1(q-1)} +c^2 (W_b^{-1})_{(q-1)(q-1)}\} e_1 e_1^\top-c (W_b^{-1})_{1(q-1)} (e_1 e_{p-1}^\top+ e_{p-1}e_1^\top)]\\
 =& (-1)^{\frac{q-1}{2}} \det[W_a-\{(2cd (-1)^{\frac{q+1}{2}}-bc^2) e_1 e_1^\top-c (-1)^{\frac{q+1}{2}} (e_1 e_{p-1}^\top+ e_{p-1}e_1^\top)]
 \end{split}
 \end{equation*}
 \begin{equation*}
     \begin{split}
 =& (-1)^{\frac{q-1}{2}} \det \begin{bmatrix}
 a+bc^2+(-1)^{\frac{q+3}{2}} 2cd & 1 & &   &(-1)^{\frac{q+3}{2}} c\\
 1 & 0 & 1 &  &\\
 & 1 & \ddots & \ddots &\\
 &   & \ddots & \ddots & 1\\
 (-1)^{\frac{q+3}{2}}c & & & 1 & 0
 \end{bmatrix}\\
 =& (-1)^{\frac{q-1}{2}} \det Z_{\{(a+bc^2+(-1)^{\frac{q+3}{2}} 2cd), (-1)^{\frac{q+3}{2}}c\}}\\
 =& (-1)^{\frac{q-1}{2}} (-1)^{\frac{p-1}{2}} (1+(-1)^{\frac{p+1}{2}} (-1)^{\frac{q+3}{2}} c)^2\\
 =& (-1)^{\frac{p+q-2}{2}} (1+(-1)^{\frac{p+q}{2}} c)^2.  
    \end{split}
\end{equation*}
\item Now, using Schur complement theorem, Lemma \ref{theta2:lemma1} and Lemma \ref{theta2:lemma2} we obtain the following,
\begin{align*}
  \det Y_{a,b,c,d}(1)=& \det \left[\begin{array}{c|c}
W_a(1) & e_{p-2}e_1^\top\\
\hline
e_1 e_{p-2}^\top & W_b\\
\end{array}\right]\\
=& \det W_b \det (W_a(1) - (e_1^\top W_b^{-1} e_1) e_{p-2} e_{p-2}^\top )\\
=& \det W_b \det W_a(1) =0.
\end{align*}
For $2\leq i \leq p-1$, 
\begin{align*}
  \det Y_{a,b,c,d}(i)=& \det \left[\begin{array}{c|c}
W_a(i) & de_1 e_1^\top+ce_1 e_{q-1}^\top+ e_{p-2}e_1^\top\\
\hline
de_1 e_1^\top+c e_{q-1} e_1^\top+ e_1 e_{p-2}^\top & W_b\\
\end{array}\right]\\
=& \det W_b \det [W_a(i) - (de_1 e_1^\top+ce_1 e_{q-1}^\top+ e_{p-2}e_1^\top)W_b^{-1} (de_1 e_1^\top+c e_{q-1} e_1^\top+ e_1 e_{p-2}^\top) ]\\ 
= & \det W_b \det [W_a(i)+ (bc^2 +(-1)^{\frac{q+3}{2}}2cd )e_1 e_1^\top + (-1)^{\frac{q+3}{2}} c (e_1 e_{p-2}^\top+e_{p-2} e_1^\top)]\\
=& (-1)^{\frac{q-1}{2}} \det Z_{(a+bc^2+(-1)^{\frac{q+3}{2}} 2cd), (-1)^{\frac{q+3}{2}}c}(i).
\end{align*}
Therefore by Lemma \ref{theta2:lemma2} we obtain, for $2\leq i \leq p-1$,
$$\det Y_{a,b,c,d}(i)=\begin{cases}
    0, & \text{if $i$ odd},\\
    (-1)^{\frac{p+q}{2}} (a+bc^2+(-1)^{\frac{q+3}{2}} 2cd), & \text{otherwise}.
\end{cases}$$
Since $W_b(1)=A_{q-2}$,
\begin{align*}
  \det Y_{a,b,c,d}(p)=& \det \left[\begin{array}{c|c}
W_a & ce_{1}e_{q-2}^\top\\
\hline
ce_{q-2} e_{1}^\top & A_{q-2}\\
\end{array}\right]\\
=& \det W_a \det (A_{q-2} - c^2 (e_1^\top W_a^{-1} e_1) e_{q-2} e_{q-2}^\top )\\
=& \det W_a \det A_{q-2} =0.
\end{align*}

Similarly, for $p+1\leq i \leq p+q-2$, 

\begin{align*}
  \det Y_{a,b,c,d}(i)=& \det \left[\begin{array}{c|c}
W_a & de_1 e_1^\top+ce_1 e_{q-2}^\top+ e_{p-1}e_1^\top\\
\hline
de_1 e_1^\top+c e_{q-2} e_1^\top+ e_1 e_{p-1}^\top & W_b(i) \\
\end{array}\right]\\
=& \det W_a \det [W_b(i) - (de_1 e_1^\top+ce_{q-2} e_1^\top+ e_1 e_{p-2}^\top) W_a^{-1} (de_1 e_1^\top+c e_1 e_{q-2}^\top+ e_{p-1} e_1^\top) ]\\ 
=& (-1)^{\frac{p-1}{2}} \det Z_{(a+b+(-1)^{\frac{p+3}{2}} 2d), (-1)^{\frac{p+3}{2}}c}(i).
\end{align*}

Therefore by Lemma \ref{theta2:lemma2} we obtain, for $p+1\leq i \leq p+q-2$,
$$\det Y_{a,b,c,d}(i)=\begin{cases}
    0, & \text{if $i$ odd}\\
    (-1)^{\frac{p+q}{2}} (a+b+(-1)^{\frac{p+3}{2}} 2d), & \text{otherwise}.
\end{cases}$$
\end{enumerate}
This completes the proof.
\end{proof}

\begin{lemma}\label{theta2:lemma4}
For odd $p,q\in \N_{\geq 2}$, and $a,b,c\in \R\setminus \{0\}$, let $\mathcal{B} \in M_{p+q-2}$ be defined by
\begin{align*}
  \mathcal{B} =\left[\begin{array}{c|c}
W_a & c e_1 e_{q-1}^\top+e_{p-1}e_1^\top\\
\hline
c e_{q-1} e_1^\top+e_1 e_{p-1}^\top & W_b\\
\end{array}\right],
\end{align*} 
where $W_a\in M_{p-1}(\R)$ and $W_b\in M_{q-1}(\R)$ are same as Lemma \ref{theta2:lemma1} and other blocks are arranged accordingly. Then $\mathcal{B}$ is nonsingular and $(\mathcal{B}^{-1})_{11}=(\mathcal{B}^{-1})_{pp}=(\mathcal{B}^{-1})_{1p}=0$.
\end{lemma}
\begin{proof}
 Since $W_a$ and $W_a$ both nonsingular, by Schur complement theorem and Lemma \ref{theta2:lemma1} we get,
 \begin{align*}
  \det \mathcal{B}=& \det W_a \det [W_b- (c e_{q-1} e_1^\top+e_1 e_{p-1}^\top) W_a^{-1}(c e_1 e_{q-1}^\top+e_{p-1}e_1^\top)] \\
  =& \det W_a \det [W_b-c (W_a^{-1})_{1(p-1)}(e_1e_{q-1}^\top+e_{q-1}e_1^\top) - (W_a^{-1})_{(p-1)(p-1)} e_1e_1^\top] \\
  =& \det W_a \det [W_b+(-1)^{\frac{p+3}{2}}c (e_1e_{q-1}^\top+e_{q-1}e_1^\top)+a e_1e_1^\top]\\
 =& \det W_a \det [W_{a+b}+(-1)^{\frac{p+3}{2}}c (e_1e_{q-1}^\top+e_{q-1}e_1^\top)]\\
  =& \det W_a \det Z_{(a+b), (-1)^{\frac{p+3}{2}} c}\neq 0.
 \end{align*}

Since $A_{p-2}$, $A_{q-2}$ are singular, by Lemma \ref{theta2:lemma1} we have,
\begin{equation} \label{eB1}
 \det \mathcal{B}(1)=\det \left[\begin{array}{c|c}
A_{p-2} & e_{p-2}e_1^\top\\
\hline
e_1 e_{p-2}^\top & W_b\\
\end{array}\right]= \det  W_b \det A_{p-2}=0,   
\end{equation}
\begin{equation} \label{eBp}
\det \mathcal{B}(p)=\det \left[\begin{array}{c|c}
W_a & ce_1e_{q-2}^\top\\
\hline
c e_{q-2} e_1^\top & A_{q-2}\\
\end{array}\right]= \det  W_a \det A_{q-2}=0,    
\end{equation} 
and
\begin{equation}
\det \mathcal{B}(1|p)=\det \left[\begin{array}{c|c}
W_1 & e_{p-1}e_{1}^\top\\
\hline
c e_{q-2} e_1^\top & A_{q-2}\\
\end{array}\right]= \det  W_1 \det [A_{q-2}- c (e_1^\top W_1^{-1} e_{p-1}) e_{q-2}e_1^\top].    
\end{equation}
 
 Here $W_1$ is an upper triangular $(p-1)\times (p-1)$ matrix with all diagonal entries equal to one. Also $W_1(1|p-1)$ is an upper triangular $(p-1)\times (p-1)$ matrix with all diagonal entries equal to zero. Thus $\det \mathcal{B}(1|p)=\det W_1 \det A_{q-2}=0.$ This implies  
 \[
    (\mathcal{B}^{-1})_{11}=\frac{\det \mathcal{B}(1)}{\det \mathcal{B}}=0, \quad (\mathcal{B}^{-1})_{pp}=\frac{\det \mathcal{B}(p)}{\det \mathcal{B}}=0,
 \]
and
\[
    (\mathcal{B}^{-1})_{1p}=(-1)^{p+1}\frac{\det \mathcal{B}(1|p)}{\det \mathcal{B}}=0. \qedhere
\]
\end{proof}

\begin{theorem}\label{theta2;main}
Let $p,q,r \in \N$ such that exactly two of them is odd. Then $\theta(p,q,r)$ has the property $(P)$.
\end{theorem}
\begin{proof}
Without loss of generality, let $p,q >1$ be odd integer and $r$ be even. We consider the block matrix $X\in M_{p+q+r-4}$ corresponding to the graph $\theta(p,q,r)$ as shown in Figure \ref{theta graph},

$$X=\left[\begin{array}{c|c}
\mathcal{B}     & e_1e_1^\top+e_p e_{r-2}^\top \\
\hline
 e_1 e_1^\top+e_{r-2} e_p^\top    & A_{r-2}
\end{array}\right],$$
where $\mathcal{B}\in M_{p+q-2}$ is same as defined in Lemma \ref{theta2:lemma4}, $A_{r-2}$ be the adjacency matrix of $P_{r-2}$, and other blocks are arranged accordingly. \\

Since $A_{r-2}$ yields property (P), using Schur complement theorem and Remark \ref{evenpathdet} we obtain,

\begin{DispWithArrows}
\det X= &\det A_{r-2} \det [\mathcal{B}-(e_1e_1^\top+e_p e_{r-2}^\top) A_{r-2}^{-1} (e_1 e_1^\top+e_{r-2} e_p^\top)]\notag \\   
=& \det A_{r-2} \det [\mathcal{B}-(e_1^\top A_{r-2}^{-1} e_{r-2}) (e_1 e_p^\top+e_p e_1^\top)]\notag \\
=& (-1)^{\frac{r-2}{2}} \det [\mathcal{B}+(-1)^{\frac{r+2}{2}}(e_1 e_p^\top+e_p e_1^\top)] \notag\\
=&(-1)^{\frac{r-2}{2}} Y_{a,b,c, (-1)^{\frac{r+2}{2}}} 
\Arrow{By Lemma~\ref{theta2:lemma3}}\\
=&(-1)^{\frac{r-2}{2}} (-1)^{\frac{p+q-2}{2}} (1+(-1)^{\frac{p+q}{2}}c)^2 \notag \\
=& (-1)^{\frac{p+q+r}{2}} (1+(-1)^{\frac{p+q}{2}}c)^2.
\end{DispWithArrows}\label{nonsingularX}
Now using Remark \ref{evenpathdet} and equation (\ref{eB1}) we see that, 
\begin{align*}
    \det X(1)=& \det \left[\begin{array}{c|c}
\mathcal{B}(1)     & e_pe_{r-2}^\top \\
\hline
 e_{r-2} e_p^\top    & A_{r-2}
\end{array}\right]\\
=& \det A_{r-2} \det [\mathcal{B}(1)- (e_{r-2}^\top A_{r-2}^{-1} e_{r-2}) e_p e_p^\top]\\
=& \det A_{r-2} \det \mathcal{B}(1) =0.
\end{align*}
and for $2\leq i \leq p-1$, using Remark \ref{evenpathdet} and Lemma \ref{theta2:lemma3} we obtain,

\begin{align}\label{firstXi}
\det X(i)= &\det \left[\begin{array}{c|c}
\mathcal{B}(i) & e_1e_1^\top+ e_{p-1} e_{r-2}^\top\\
\hline
 e_1 e_1^\top +e_{r-2} e_{p-1}^\top   & A_{r-2}
\end{array}\right] \notag \\
=& \det A_{r-2} \det [\mathcal{B}(i) - (e_1e_1^\top+ e_{p-1} e_{r-2}^\top) A_{r-2}^{-1} (e_1 e_1^\top +e_{r-2} e_{p-1}^\top ) ] \notag \\
=& (-1)^{\frac{r-2}{2}} \det [\mathcal(B)(i)+(-1)^{\frac{r+2}{2}}(e_1e_{p-1}^\top+e_{p-1} e_1^\top)]\notag \\
=& (-1)^{\frac{r-2}{2}} \det Y_{a,b,c,(-1)^{\frac{r+2}{2}}}(i)\notag \\
=& \begin{cases}
0, & \text{for $i$ odd,}\\
(-1)^{\frac{r-2}{2}}(-1)^{\frac{p+q}{2}} (a+bc^2+(-1)^{\frac{ q+3}{2}} (-1)^{\frac{r+2}{2}} 2c), & \text{for $i$ even,}
\end{cases}\notag \\
=& \begin{cases}
0, & \text{for $i$ odd,}\\
(-1)^{\frac{p+q+r-2}{2}} (a+bc^2+(-1)^{\frac{q+r+1}{2}} 2c), & \text{for $i$ even.}
\end{cases}
\end{align}
\begin{align*}
\det X(p)=& \det \left[\begin{array}{c|c}
\mathcal{B}(p)     & e_1 e_{1}^\top \\
\hline
 e_{1} e_1^\top    & A_{r-2}
\end{array}\right]\\
=& \det A_{r-2} \det [\mathcal{B}(p)- (e_{1}^\top A_{r-2}^{-1} e_{1}) e_1 e_1^\top]\\
=& \det A_{r-2} \det \mathcal{B}(p) =0. 
\end{align*}
Similarly for $p+1\leq i \leq p+q-2$, we get
\begin{align}\label{secondXi}
\det X(i)= &\det \left[\begin{array}{c|c}
\mathcal{B}(i)     & e_1e_1^\top+ e_{p} e_{r-2}^\top\\
\hline
 e_1 e_1^\top +e_{r-2} e_{p}^\top   & A_{r-2}
\end{array}\right]\notag \\
=& \det A_{r-2} \det [\mathcal{B}(i) - (e_1e_1^\top+ e_{p} e_{r-2}^\top) A_{r-2}^{-1} (e_1 e_1^\top +e_{r-2} e_{p}^\top ) ]\notag \\
=& (-1)^{\frac{r-2}{2}} \det [\mathcal(B)(i)+(-1)^{\frac{r+2}{2}}(e_1e_{p}^\top+e_{p} e_1^\top)]\notag \\
=& (-1)^{\frac{r-2}{2}} \det Y_{a,b,c,(-1)^{\frac{r+2}{2}}}(i) \notag \\
=& \begin{cases}
0, & \text{for $i$ odd,}\\
(-1)^{\frac{r-2}{2}}(-1)^{\frac{p+q}{2}} (a+b+(-1)^{\frac{p+3}{2}} (-1)^{\frac{r+2}{2}}2), & \text{for $i$ even,}
\end{cases}\notag \\
=& \begin{cases}
0, & \text{for $i$ odd},\\
(-1)^{\frac{p+q+r-2}{2}} (a+b+(-1)^{\frac{p+r+1}{2}} 2), & \text{for $i$ even.}
\end{cases}
\end{align}
Since $\mathcal{B}$ is non singular by Lemma \ref{theta2:lemma4}, the Schur Complement theorem implies that
\begin{align*}
  \det X(p+q-1)=& \det \left[\begin{array}{c|c}
\mathcal{B}     & e_p e_{r-3}^\top \\
\hline
 e_{r-3} e_p^\top    & A_{r-2}(1)
\end{array}\right]\\
=&\det \mathcal{B} \det [A_{r-2}(1)-(e_p^\top \mathcal{B}^{-1} e_p) e_{r-3} e_{r-3}^\top]\\
=& \det \mathcal{B} \det A_{r-2}(1)=0.
\end{align*}
For $p+q-1\leq i < p+q+r-4$, using Lemma \ref{theta2:lemma4} we obtain
\begin{align*}
  \det X(i)=& \det \left[\begin{array}{c|c}
\mathcal{B}     & e_1e_1^\top+e_p e_{r-3}^\top \\
\hline
 e_1e_1^\top+e_{r-3} e_p^\top    & A_{r-2}(i-p-q+2)
\end{array}\right]\\
=&\det \mathcal{B} \det [A_{r-2}(i-p-q+2)-(e_1e_1^\top+e_{r-3} e_p^\top) \mathcal{B}^{-1} (e_1e_1^\top+e_p e_{r-3}^\top)]\\
=& \det \mathcal{B} \det A_{r-2}(i-p-q+2)=0.
\end{align*}
and 
\begin{align*}
  \det X(p+q+r-4)=& \det \left[\begin{array}{c|c}
\mathcal{B}     & e_1 e_{1}^\top \\
\hline
 e_{1} e_1^\top    & A_{r-2}(r-2)
\end{array}\right]\\
=&\det \mathcal{B} \det [A_{r-2}(r-2)-(e_1^\top \mathcal{B}^{-1} e_1) e_{1} e_{1}^\top]\\
=& \det \mathcal{B} \det A_{r-2}(r-2)=0.
\end{align*}
From equation (\ref{nonsingularX}), (\ref{firstXi}), (\ref{secondXi}) we can say that $\theta(p,q,r)$ has property $(P)$ if the following equations has solution for $p,q$ odd and $r$ even: 
\begin{equation}\label{theta2}
    \begin{split}
      &1+(-1)^{\frac{p+q}{2}}c\neq 0,\\  
 &a+bc^2+(-1)^{\frac{q+r+1}{2}} 2c =0,\\
 & a+b+(-1)^{\frac{p+r+1}{2}} 2 =0.
    \end{split}
\end{equation}
  
However, we are providing a solution set of equation (\ref{theta2}) in the following table,

\begin{table}[h!]
\centering
\begin{tabular}{|c|c|c|c|}
\hline
$\theta(p,q,r)$ & $a$ & $b$ & $c$ \\ \hline
$\theta(4l-1, 4s-1,2k), k$ \text{odd} & $3$ & $-1$ & $-3$ \\ \hline
$\theta(4l+1, 4s+1, 2k), k$ \text{odd} & $-3$ & $1$ & $-3$ \\ \hline
$\theta(4l-1, 4s+1, 2k), k$ \text{odd} & $3$ & $-1$ & $3$ \\ \hline
$\theta(4l+1, 4s-1, 2k), k$ \text{odd} & $ -3$ & $1$ & $3$ \\ \hline
$\theta(4l-1, 4s-1, 2k), k$ \text{even} & $-3$ & $1$ & $-3$ \\ \hline
$\theta(4l+1, 4s+1, 2k), k$ \text{even} & $3$ & $-1$ & $-3$ \\ \hline
$\theta(4l-1, 4s+1, 2k), k$ \text{even} & $-3$ & $1$ & $3$ \\ \hline
$\theta(4l+1, 4s-1, 2k), k$ \text{even} & $3$ & $-1$ & $3$ \\ \hline
\end{tabular}
\caption{}
\label{tab:sample}
\end{table}
\newpage
Hence, the proof.
\end{proof}

Summarizing the results of Theorem \ref{theta;odd}, \ref{thm:main_theta}, and \ref{theta2;main} we conclude the following:
\begin{theorem}
 The theta graph $\theta(p,q,r)$ has the property $(P)$ if and only if at least one of $p, q$ and $r$ is even. 
\end{theorem}

\bibliographystyle{abbrv}
\bibliography{ref}

\end{document}